\documentclass[10pt, reqno]{amsart}

\allowdisplaybreaks
\usepackage{amssymb,amsthm,amsmath,bm,mathtools}
\usepackage[numbers,sort&compress]{natbib}
\usepackage{mathscinet}
\usepackage{enumitem}

\title[Inviscid limit for incompressible axisymmetric flow]{On the inviscid limit for incompressible axisymmetric flow in the exterior of a cylinder}
\author{Jitao Liu, \, Yunxiao Zhao}
\address[Jitao Liu]{Department of Mathematics, School of Mathematics, Statistics and Mechanics, Beijing University of Technology, Beijing, 100124, P. R. China.}
\email{jtliu@bjut.edu.cn,\,\,\,jtliumath@qq.com}
\address[Yunxiao Zhao] {Department of Mathematics, School of Mathematics, Statistics and Mechanics, Beijing University of Technology, Beijing, 100124, P. R. China.}
\email{yunxiaozhao@emails.bjut.edu.cn,\,\,\,yunxiaozhao0826@163.com}


\newcommand{\dd}{\,\mathrm{d}}

\newcommand{\p}{\partial}
\newcommand{\Om}{\Omega}

\DeclareMathOperator*{\esssup}{ess\,sup}

\DeclareMathOperator{\supp}{supp}
\DeclareMathOperator{\tdiv}{\widetilde{div}}
\DeclareMathOperator{\tcurl}{\widetilde{curl}}

\theoremstyle{plain}
\newtheorem{corollary}{Corollary}[section]
\newtheorem{theorem}{Theorem}[section]
\newtheorem{lemma}{Lemma}[section]
\newtheorem{proposition}{Proposition}[section]

\theoremstyle{definition}
\newtheorem{definition}{Definition}[section]

\newtheorem{remark}{Remark}[section]

\let\f=\frac
\let\p=\partial
\def\R{\mathbb R}

\newcommand{\beq}{\begin{equation}}
\newcommand{\eeq}{\end{equation}}
\newcommand{\ben}{\begin{eqnarray}}
\newcommand{\een}{\end{eqnarray}}
\newcommand{\beno}{\begin{eqnarray*}}
\newcommand{\eeno}{\end{eqnarray*}}

\newcommand{\uu}{\bm{u}}
\newcommand{\tu}{\tilde{\bm{u}}}
\newcommand{\tn}{\tilde{\nabla}}
\newcommand{\Dc}{\mathcal D}          
\newcommand{\ul}[1]{[\![#1]\!]}      

\begin{document}

\begin{abstract}
In this paper, we study the vanishing viscosity limit of the three-dimensional incompressible Navier-Stokes equations in the exterior of a cylinder, with axisymmetric swirl data and Navier-slip boundary conditions of friction coefficient $\alpha\geq0$. We prove that, as the viscosity tends to zero, the
Navier--Stokes solutions with swirl converge, up to a subsequence,
to an axisymmetric weak solution of the
incompressible Euler equations without swirl in $C([0,T];L^q_{\mathrm{loc}}(\Omega))$ under the condition $\|ru_{0\theta}^\nu\|_{L^q(\Omega)}=O(\nu^{\frac12-\frac1q})$ for $8<q\leq\infty$. A fundamental difficulty arises from the boundary behavior of the normalized azimuthal vorticity
$
\Gamma:=\frac{\omega_\theta^\nu}{r},
$
whose wall value is coupled to the axial velocity through $\Gamma|_{\partial\Omega}=-\alpha u_z^\nu$. This nonhomogeneous boundary coupling destroys the direct vorticity estimates available in the perfect-slip case and constitutes the main obstacle to obtaining viscosity-uniform estimates. By exploiting viscosity-uniform estimates for the swirl variable $\Upsilon:=r u_\theta^\nu$ and a boundary De Giorgi iteration, we obtain the key local $L^p$ estimates for $\Gamma$ under low-regularity assumptions. The remaining issue is to control the boundary quantity $\Lambda:= \alpha\|u_z^\nu\|_{L^\infty(\partial\Omega\times(0,T))}$, which enters the resulting estimate for $\Gamma$ and leads to a coupled velocity--vorticity problem. To overcome this difficulty, we establish wall-uniform local estimates for the meridional velocity and combine them with a Giaquinta-type iteration to control the boundary trace in terms of the same local vorticity norm. This allows the resulting coupled estimates for $\Gamma$ and $\Lambda$ to be closed uniformly with respect to the viscosity. Moreover, these estimates provide the compactness required for the vanishing-viscosity limit and, in particular, allow the swirl component to disappear in the limit. In contrast to the local-in-time inviscid-limit results for general three-dimensional flows obtained in the seminal works of Iftimie and Sueur \cite{IS11} and Masmoudi and Rousset \cite{MR12}, our work establishes global-in-time convergence for a special class of three-dimensional flows, namely, axisymmetric flows.
\end{abstract}
\maketitle

\section{Introduction and main results}
\label{intro}
\setcounter{equation}{0}

In this paper, we consider the following 3D incompressible Navier--Stokes equations
\begin{equation}\label{3D}
\left\{
\begin{array}{ll}
\partial_t\bm{u}^{\nu}-\nu\Delta\bm{u}^{\nu}
+(\bm{u}^{\nu}\cdot\nabla)\bm{u}^{\nu}
+\nabla p^{\nu}=0,\quad&\hbox{in}\,\,\Omega,
\\[0.3em]
\nabla\cdot\bm{u}^{\nu}=0,\quad&\hbox{in}\,\,\Omega,
\\[0.3em]
\bm{u}^{\nu}(\bm{x},0)=\bm{u}_0^{\nu},\quad&\hbox{in}\,\,\Omega,
\end{array}
\right.
\end{equation}
in the exterior of a cylinder
$
\Omega=\{(x,y,z)\in\mathbb{R}^3|\ x^2+y^2> 1\},
$
subject to the Navier--slip boundary condition
\begin{equation}\label{nsb}
\bm{u}^{\nu}\cdot\bm{n}=0,\qquad
2D(\bm{u}^{\nu})\bm{n}\cdot\bm{\tau}
+\alpha\,\bm{u}^{\nu}\cdot\bm{\tau}=0,
\qquad \text{on } \partial\Omega.
\end{equation}
Here \(\bm{u}^\nu\) and \(p^\nu\) denote the velocity field and the pressure,
respectively, and
$
\bm{D}(\bm{u}^{\nu})=\frac12\bigl(\nabla\bm{u}^{\nu}+(\nabla\bm{u}^{\nu})^{T}\bigr)
$
is the deformation tensor. Moreover, \(\bm{n}=-\bm{e}_r\) is the unit outward normal
vector on \(\partial\Omega\), and \(\bm{\tau}\) denotes any unit tangential vector.
In particular, on \(\partial\Omega\) we may choose the two orthonormal tangential directions
$
\bm{\tau}_1=\bm{e}_\theta, \bm{\tau}_2=\bm{e}_z.
$
Moreover, we denote by $L_\sigma^2(\Omega)$ the space of divergence free vector fields tangent to the boundary in $L^2(\Omega)$.
If $\nu=0$, system $\eqref{3D}-\eqref{nsb}$ can reduce to the corresponding Euler system
\ben\label{Euler}
\begin{cases}
  \partial_t \bm u + \bm u\cdot\nabla \bm u = -\nabla p, & \text{in } \Omega,\\
  \operatorname{div}\bm u = 0, & \text{in } \Omega,\\
  \bm{u}(\bm{x},0)=\bm{u}_0, & \text{in } \Omega,
\end{cases}
\een
with the classical boundary condition
\ben\label{permeable}
\bm u\cdot\bm n = 0, & \text{on } \partial\Omega.
\een

The vanishing viscosity limit of the Navier--Stokes equations in the presence of
physical boundaries has long attracted considerable attention and remains a
central problem in mathematical fluid dynamics. Its main difficulty stems from the
vorticity generated at the boundary, which need not vanish as the viscosity tends
to zero.
Under the no-slip condition, Kato \cite{Kato84}
gave a celebrated criterion characterizing the inviscid limit in the energy space
in terms of the vanishing of the viscous energy dissipation in a thin boundary
layer of width proportional to $\nu$. The validity of the limit has been
established for analytic data by Sammartino and Caflisch \cite{SC98}, and for data
with suitable structure or localization by Maekawa \cite{Mae14} and by Constantin,
Kukavica and Vicol \cite{CKV15}, among others; nevertheless, the unconditional
convergence for general data in two or three dimensions is still out of reach, and
is tied to the well-posedness of the Prandtl boundary-layer equations.
The situation is considerably more favorable under the Navier-slip condition
\eqref{nsb}, which permits tangential slip and thereby produces a weaker boundary
layer. In two dimensions, Clopeau, Mikeli\'c and Robert \cite{CMR98} first proved
that, for bounded initial vorticity, the Navier--Stokes solutions converge to a
solution of the incompressible Euler equations as $\nu\to0$. This result was
subsequently extended by Lopes Filho, Nussenzveig Lopes and Planas \cite{LNP} to
$L^p$ initial vorticity with $p>2$. Related developments include the well-posedness
and inviscid-limit analysis of Kelliher \cite{Kel06}, the quantitative rates of
Iftimie and Planas \cite{IP06}, the boundary-layer expansions of Iftimie and Sueur
\cite{IS11}, the $L^p$ theory of Beir\~ao da Veiga and Crispo \cite{BdVC10}, and
the uniform regularity estimates of Masmoudi and Rousset \cite{MR12} that also
cover the three-dimensional case. More recently, Ayd{\i}n and Kukavica \cite{AK} lowered the
conormal regularity requirements in the half-space $\mathbb{R}^3_+$,
and Ayd{\i}n \cite{Ayd} further refined this approach in
$L^p$-based conormal spaces.

The mechanism underlying the two-dimensional Navier-slip theory is best seen at
the level of the vorticity.
For 2D incompressible flows under \eqref{nsb}, the
boundary condition satisfied by the vorticity $\omega^\nu$ is inhomogeneous and
couples to the tangential velocity,
\beno
\omega^\nu=(2\kappa-\alpha)\bm{u}^\nu\cdot\bm{\tau},
\qquad \text{on } \partial\Omega,
\eeno
where $\kappa$ is the curvature of $\partial\Omega$.
Based on this observation, Lopes Filho, Nussenzveig Lopes and Planas \cite{LNP} reduced the
analysis, by means of auxiliary (barrier) functions and the weak maximum
principle, to the control of the boundary source term through the quantity
$\Lambda:=\|(2\kappa-\alpha)\bm{u}^\nu\cdot\bm{\tau}\|_{L^\infty(\partial\Omega\times(0,T))}$,
which furnishes the uniform-in-$\nu$ vorticity bounds required to pass to the limit.

For three-dimensional flows, the vortex-stretching term
$(\bm{\omega}^\nu\cdot\nabla)\bm{u}^\nu$
renders both the global regularity and the inviscid limit far more challenging
than in two dimensions. A natural intermediate class, and the setting of the
present paper, is that of axisymmetric flows. In cylindrical coordinates
$(r,\theta,z)$, such a flow takes the form
\[
  \bm{u}^\nu = u_r^\nu(r,z,t)\,\bm{e}_r
  + u_\theta^\nu(r,z,t)\,\bm{e}_\theta
  + u_z^\nu(r,z,t)\,\bm{e}_z,
\]
so that the components in the cylindrical frame are independent of the azimuthal
angle $\theta$; the component $u_\theta^\nu$ is called the swirl.
When the swirl is absent ($u_\theta^\nu\equiv0$), the azimuthal vorticity is
transported without stretching, and the system reduces to a two-dimensional
problem for the meridional velocity
$\tilde{\bm{u}}^\nu=(u_r^\nu,u_z^\nu)$ in the half-plane $\{(r,z):r>0\}$;
in this case global well-posedness of weak solutions is classical
\cite{Ladyzhenskaya, Ukhovskii-Yudovich}. The presence of a nontrivial swirl,
however, destroys this reduction: the azimuthal vorticity equation acquires a
nonlinear source term involving $u_\theta^\nu$, and the flow retains a genuinely
three-dimensional character.

This difficulty manifests itself already at the level of well-posedness. In an
exterior cylindrical domain, the global well-posedness of axisymmetric
Navier--Stokes equations with swirl was not obvious for low-regularity data.
Abe and Seregin \cite{AS} made a fundamental contribution by observing that the
quantity $\Upsilon:=r u_\theta^\nu$ satisfies a source-free transport--diffusion
equation:
\[
  \partial_t\Upsilon + \tilde{\bm{u}}\cdot\tilde\nabla\Upsilon
  -\Delta\Upsilon+\frac{2}{r}\partial_r\Upsilon=0.
\]
Under the perfect-slip condition $\alpha=0$, the boundary condition for
$\Upsilon$ reduces to a Robin condition
$\partial_n\Upsilon+2\Upsilon=0$, whose sign is compatible with the maximum
principle. As in the two-dimensional work of Lopes Filho, Nussenzveig Lopes and
Planas \cite{LNP}, the boundary term must therefore be controlled; in the
exterior-cylinder setting, however, one must additionally rule out the
possibility that the maximum is attained at spatial infinity. Abe and Seregin
overcame this by introducing a penalized function
\[
  \Upsilon^\varepsilon(\bm{x},t)
  = \Upsilon(\bm{x},t) - \varepsilon\bigl(At+|\bm{x}|^2\bigr),
\]
which forces the maximum of $\Upsilon^\varepsilon$ to be attained at a finite
point. The classical maximum principle then yields the global bound
$\|\Upsilon(t)\|_{L^\infty}\le\|\Upsilon_0\|_{L^\infty}$. This principle requires,
in its direct form, the regularity
\[
  \Upsilon\in C^{2,1}(\overline{\Omega}\times(0,T])\cap
  C(\overline{\Omega}\times[0,T]),\qquad
  \tilde{\bm{u}}^\nu\in C(\overline{\Omega}\times[0,T]).
\]
Since mild solutions do not satisfy these conditions a priori, they
use the analyticity of the associated semigroup to prove the necessary
regularity for smooth data and then close the argument by approximation.

In a recent work, Liu \cite{Liu} extended the analysis to the general
Navier-slip condition $\alpha\ge0$ and establishes global well-posedness of
axisymmetric weak solutions under only $L^2$ initial data, thereby relaxing the
regularity requirements of \cite{AS}. Moreover, Liu identified a mechanism for
the vanishing-viscosity limit with nontrivial swirl. The key is the
viscosity-dependent smallness condition
\[
  \|r u_{0\theta}^\nu\|_{L^2(\Omega)}=O(\sqrt{\nu}),
\]
under which the swirl vanishes as $\nu\to0$, while the meridional velocity $\tilde{\bm{u}}^\nu$
converges to a weak solution of the swirl-free axisymmetric Euler equations.
A crucial ingredient is a viscosity-uniform $L^2$ estimate for the rescaled
azimuthal vorticity $\Gamma:=\omega_\theta^\nu/r$, which satisfies
\begin{equation}\label{intro-gamma}
  \partial_t\Gamma + \tilde{\bm{u}}\cdot\tilde\nabla\Gamma
  -\nu\left(\partial_{rr}+\partial_{zz}+\frac{3}{r}\partial_r\right)\Gamma
  = f,\qquad
  f:=\frac{\partial_z(u_\theta^\nu)^2}{r^2}.
\end{equation}
Multiplying \eqref{intro-gamma} by $\Gamma$ and integrating over $\Omega$ gives
\begin{equation}\label{esti-gamma}
  \frac12\frac{{\rm d}}{{\rm d}t}\|\Gamma\|_{L^2(\Omega)}^2
  +\nu\|\tilde\nabla\Gamma\|_{L^2(\Omega)}^2
  -\nu\int_{\partial\Omega}\Gamma\,\partial_n\Gamma\,{\rm d}\bm{S}
  +\nu\int_{\partial\Omega}|\Gamma|^2\,{\rm d}\bm{S}
  = \int_\Omega f\Gamma\,{\rm d}\bm{x}.
\end{equation}
In the perfect-slip case $\alpha=0$ treated in \cite{Liu}, the vorticity boundary
condition yields the homogeneous Dirichlet condition
$\Gamma|_{\partial\Omega}=0$, so the boundary contribution in \eqref{esti-gamma}
disappears and the energy estimate closes. Together with the smallness of the
swirl, this produces a viscosity-uniform local $H^1$ bound for the meridional
velocity $\tilde{\bm{u}}$, which provides the compactness needed to pass to
the inviscid limit.
The situation becomes fundamentally different under a general Navier-slip
condition with $\alpha\neq0$. Then the boundary relation is
\begin{equation}\label{bound-gamma-alpha}
  \Gamma|_{\partial\Omega} = -\alpha\, u_z^\nu,
\end{equation}
and the boundary flux in \eqref{esti-gamma} no longer vanishes:
\[
  -\nu\int_{\partial\Omega}\Gamma\,\partial_n\Gamma\,{\rm d}\bm{S}
  =
  \alpha\nu\int_{\partial\Omega}u_z^\nu\,\partial_n\Gamma\,{\rm d}\bm{S}.
\]
Since $\Gamma$ no longer satisfies a favorably signed Robin condition and no
boundary information on $\partial_n\Gamma$ is available, neither the direct energy
method nor the maximum-principle approach of the perfect-slip case carries over
without substantial new ideas.

\vskip .1in
In this paper, we attempt to develop a simple approach to the vanishing viscosity limit problem for system \eqref{3D} subject to boundary condition \eqref{nsb} with $\alpha\geq0$.
As a first step, we establish the global well-posedness
and $H^2$-regularity of strong axisymmetric
solutions to the Navier--Stokes system.
Our first result is stated as follows.

\begin{theorem}\label{glwp}
Let $\nu>0$ and $\alpha\geq0$.
Suppose that
$\bm u_0^\nu\in H^2(\Omega)\cap L^2_\sigma(\Omega)$
is axisymmetric and satisfies the
Navier--slip boundary conditions
\begin{equation}\label{eq:compat}
\bm u_0^\nu\cdot\bm n=0,\qquad
2D(\bm u_0^\nu)\bm n\cdot\bm\tau
+\alpha\bm u_0^\nu\cdot\bm\tau=0
\quad\text{on }\partial\Omega.
\end{equation}
Then the system
\eqref{3D}--\eqref{nsb}
admits a unique global axisymmetric
strong solution $\bm u^\nu$ satisfying,
for every $T>0$,
\[
\bm u^\nu\in C([0,T];H^2(\Omega)),
\]
and
\[
\partial_t\bm u^\nu
\in C([0,T];L^2(\Omega))
\cap L^2((0,T);H^1(\Omega)).
\]
\end{theorem}
While Theorem~\ref{glwp} establishes global
strong solvability for each fixed viscosity,
the inviscid limit requires estimates
uniform in $\nu$.
To this end, we exploit the axisymmetric
structure to overcome the boundary-induced
difficulties and establish our main
convergence result.

\begin{theorem}
\label{thm:main}
Let $\alpha\ge 0$, $2<p<\infty$ and $8<q\le\infty$. For $0<\nu\le 1$, let
$\bm u_0^\nu$ satisfy the assumptions of Theorem~\ref{glwp}, and let
$\bm u^\nu$ be the corresponding global strong solution.
Suppose that $\|\bm u_0^\nu\|_{L^2(\Omega)}$ and $\|\omega_{0\theta}^\nu\|_{L^p(\Omega)}$ are uniformly bounded in $\nu$ and
\begin{equation}\label{eq:initial-uniform}
    \|ru_{0\theta}^\nu\|_{L^q(\Omega)}
    =O\!\left(\nu^{\frac12-\frac1q}\right)
    \quad\text{as }\nu\to0.
\end{equation}
Assume further that
$
\widetilde{\bm u}_0^\nu
\longrightarrow \bm u_0$ in
$L^2_{\mathrm{loc}}(\Omega),
$
where $\bm u_0$ is axisymmetric and has
no swirl.
Then there exist
an axisymmetric
swirl-free weak solution to the Euler system \eqref{Euler}--\eqref{permeable}, $\bm u\in C([0,T];L^\infty_{\mathrm{loc}}(\Om))$ and a subsequence $\nu_k\to0$ such that,
for every $T>0$,
\begin{equation}\label{eq:main-convergence}
 \tu^{\nu_k}\longrightarrow \bm{u},
 \qquad u_\theta^{\nu_k}\longrightarrow0
 \quad\text{strongly in }C([0,T];L^q_{\mathrm{loc}}(\Om)).
\end{equation}
In particular, for $q=\infty$, assumption \eqref{eq:initial-uniform} shows
$\|ru_{0\theta}^\nu\|_{L^\infty(\Omega)}=O(\sqrt{\nu})$, and
\eqref{eq:main-convergence} gives convergence in
$C([0,T];L^\infty_{\mathrm{loc}}(\Omega))$.
\end{theorem}

\begin{remark}\leavevmode
\begin{enumerate}[label=(\roman*), leftmargin=*]
\item The assumption that $\|\bm u_0^\nu\|_{L^2(\Omega)}$ and $\|\omega_{0\theta}^\nu\|_{L^p(\Omega)}$ are uniformly bounded in $\nu$ is essential for establishing
viscosity-uniform estimates. In particular, it excludes initial data
for which either of these norms grows like
$\nu^{-\beta}$ as $\nu\to0$, for any $\beta>0$.
\item The smallness condition
\eqref{eq:initial-uniform}
allows the viscous flows to possess nonzero
swirl, while ensuring that the swirl component
vanishes as $\nu\to0$.
Thus, the inviscid limit describes a transition
from axisymmetric Navier--Stokes flows with
swirl to swirl-free Euler flows.
\end{enumerate}
\end{remark}

\begin{remark}
In fact, in \eqref{eq:main-convergence},
$\tu^{\nu_k}\longrightarrow \bm{u}
~\text{strongly in }C([0,T];L^\infty_{\mathrm{loc}}(\Om))$,
please see $\eqref{CLinfty1}-\eqref{medo}$ for details.
Moreover, the limiting velocity $\bm u$ has no swirl, which implies that
$\bm u\in C([0,T];L^\infty_{\mathrm{loc}}(\Omega))$.
\end{remark}

\begin{remark}
The local-in-space nature of the convergence in
Theorem~\ref{thm:main} stems from the
unboundedness of $\Omega$.
Indeed, our compactness argument is carried
out on bounded subdomains,
which leads to convergence
in $C([0,T];L^q_{\mathrm{loc}}(\Omega))$
rather than in the global $L^q(\Omega)$
topology.
\end{remark}

\begin{remark}
Unlike the local-in-time inviscid-limit results for general
three-dimensional flows established by \cite{IS11} and \cite{MR12}, Theorem \ref{thm:main} establishes
global-in-time convergence, in the sense that the
vanishing-viscosity limit holds on every finite time
interval $[0,T]$, for arbitrary $T>0$.
This distinction is made possible by exploiting the
special structure of axisymmetric flows, together with
the prescribed smallness of the initial swirl. Moreover,
Theorem~\ref{thm:main} requires
lower assumptions on the initial data compared with the high-order conormal Sobolev regularity
with $m>6$ imposed by \cite{MR12}.
.
\end{remark}

\begin{remark}
Compared with Liu~\cite{Liu},
Theorem~\ref{thm:main} provides a more refined
analysis of the inviscid limit in two aspects.
First, it covers the perfect-slip case
$\alpha=0$.
Second, it strengthens the convergence from
$C([0,T];L^2_{\mathrm{loc}}(\Omega))$
to
$C([0,T];L^\infty_{\mathrm{loc}}(\Omega))$,
thereby providing a sharper characterization
of the boundary-layer effects.
In the regime  $\alpha>0$, the nonhomogeneous boundary
condition for the azimuthal vorticity introduces
additional analytical difficulties, as discussed below.
\end{remark}

\subsection*{Main difficulties and strategy}

We conclude this introduction by highlighting the main analytical
difficulties and the mechanisms used to overcome them. For an axisymmetric
flow with swirl, the normalized azimuthal vorticity
$
    \Gamma:=\frac{\omega_\theta^\nu}{r}
$
satisfies a convection--diffusion equation with the swirl-generated source
term
$
    \frac{\partial_z(u_\theta^\nu)^2}{r^2}.
$
Thus, unlike in the no-swirl setting, a direct maximum-principle argument for
$\Gamma$ is no longer available. To overcome it, we first show an $L^p~(2<p\leq\infty)$ estimate for the quantity $\Upsilon:=r u_\theta^\nu$,
which plays a key role in controlling the source term.
We then decompose $ \Gamma=\Gamma_1+\Gamma_2, $ where $\Gamma_2$ carries the initial vorticity and is controlled by a global $L^p$ energy estimate, while $\Gamma_1$ contains both the swirl source and the nonhomogeneous wall value. To obtain pointwise control of $\Gamma_1$ without relying on viscosity-uniform higher-order regularity or pointwise derivative estimates, we apply a De Giorgi iteration based on truncated energy estimates and level-set information. This yields \[ |\Gamma_1|\leq \Lambda+M, \qquad \Lambda:= \alpha\|u_z^\nu\|_{L^\infty(\partial\Omega\times(0,T))}, \] where, crucially, the threshold $M$ is independent of both $\Lambda$ and $\nu$. Here $\Lambda$ is correspondence with the boundary condition for $\Gamma$, which implies that the vorticity
estimate and the boundary trace estimate are coupled, and neither can be
closed independently. So, the natural question is how to control $\Lambda$ uniformly along the
unbounded cylindrical wall. A global spatial estimate is unnecessarily
strong for this purpose, whereas an estimate on a single bounded region
does not provide uniform control along the unbounded axial direction. To bridge these two scales, we
introduce a wall-attached, axially uniformly local seminorm,
defined on half-discs whose centers range over the boundary.
To bridge these two scales, we introduce a wall-attached,
axially uniformly local seminorm
\[
    \ul{h}_R
    :=\sup_{z_0\in\R}\|h\|_{L^p(\Dc_R(z_0))},
    \qquad R\geq1,
\]
where $\Dc_R(z_0)\subset\Omega$ is the solid of revolution
about the $z$-axis generated by the half-disc
$
    D_R(z_0)
    :=\bigl\{(r,z)\in(1,\infty)\times\mathbb{R}:
    (r-1)^2+(z-z_0)^2<R^2\bigr\}.
$
This localization preserves uniformity with respect to the
axial position while retaining the local information needed
for the trace estimate.

A further difficulty arises when deriving the corresponding local $W^{1,p}$ estimate for the meridional velocity $\tu^\nu$. A standard cutoff argument followed by the div--curl estimate leads to an inequality of the form
\beno
\|\tu^\nu\|_{W^{1,p}(\Omega\cap B_R)} \leq \varepsilon \|\tu^\nu\|_{W^{1,p}(\Omega\cap B_{2R})} +\text{other terms~(can be controlled)},
\eeno
where $\varepsilon$ is a sufficiently small parameter.
Thus, the
localization introduces a mismatch of radii, and a direct estimate at a
fixed radius does not close. To remove this loss, we apply Giaquinta's
iteration lemma to the nested family of wall-attached half-discs. More
precisely, setting
\beno
    Z(s):=
    \sup_{z_0\in\mathbb R}
    \|\tu^\nu\|_{W^{1,p}(D_s(z_0))},
\eeno
the localized div--curl and interpolation estimates lead to an inequality
of the form
\beno
    Z(s)
    \leq
    \vartheta Z(t)
    +\frac{A}{(t-s)^\beta}
    +B,
    \quad
    s<t,\quad A,~B,~\beta\geq0,\quad 0<\vartheta<1.
\eeno
Giaquinta's iteration eliminates the larger-radius quantity $Z(t)$ and
yields a closed wall-uniformly local $W^{1,p}$ estimate.

A final difficulty concerns the strong
convergence of solutions in the
$L^\infty$ space.
The viscosity-uniform estimates do not
provide uniform higher-order Sobolev
bounds for the velocity field,
and boundedness in $L^\infty$ alone
does not yield strong compactness.
We overcome this difficulty by exploiting
the special axisymmetric structure.
The local $W^{1,p}$ estimates for the
meridional velocity $\tu^\nu$, with $p>2$,
allow us to upgrade the convergence
from $C([0,T];L^2_{\mathrm{loc}}(\Omega))$
to $C([0,T];L^\infty_{\mathrm{loc}}(\Omega))$
through a two-dimensional
Gagliardo--Nirenberg inequality.
Meanwhile, the global $H^2$-regularity for the meridional velocity $\tu^\nu$, together with the $L^\infty$ estimate for
the swirl variable $\Upsilon=ru_\theta^\nu$,
implies uniform convergence of the swirl component to zero in
$C([0,T];L^\infty_{\mathrm{loc}}(\Omega))$ as $\nu\to0$.

Here is the arrangement of the remaining chapters of the article. In section 2, plenty of helpful lemmas and classical results will be revealed.  Section 3 is devoted to the proof of Theorem \ref{glwp}. Section 4 and Section 5 contain the viscosity-uniform estimates for the swirl
and azimuthal vorticity, respectively. In Section 6, the proof of Theorem \ref{thm:main} is finished.

\section{Preliminaries}
\label{prel}
\label{sec:prel}
\numberwithin{equation}{section}

\subsection{Notation and axisymmetric formulation}
\label{subsec:notation-axisym}

\subsubsection{Cylindrical basis and differential operators}
We use the standard orthonormal cylindrical basis
\[
\bm{e}_r=(\cos\theta,\sin\theta,0),\qquad
\bm{e}_\theta=(-\sin\theta,\cos\theta,0),\qquad
\bm{e}_z=(0,0,1).
\]
Accordingly, the velocity field is decomposed as
\[
\bm{u}^\nu=u_r^\nu \bm{e}_r+u_\theta^\nu \bm{e}_\theta+u_z^\nu \bm{e}_z.
\]

In cylindrical coordinates,
\[
\nabla
=\bm{e}_r\partial_r+\frac1r\bm{e}_\theta\partial_\theta+\bm{e}_z\partial_z,
\qquad
\nabla\cdot\bm{u}^\nu
=\partial_r u_r^\nu+\frac{u_r^\nu}{r}
+\frac1r\partial_\theta u_\theta^\nu+\partial_z u_z^\nu,
\]
and
\[
\bm{u}^\nu\cdot\nabla
=u_r^\nu\partial_r+\frac{u_\theta^\nu}{r}\partial_\theta+u_z^\nu\partial_z.
\]
We also introduce the scalar cylindrical Laplacian
\[
\Delta
:=\partial_{rr}+\frac1r\partial_r+\frac1{r^2}\partial_{\theta\theta}+\partial_{zz}.
\]

\subsubsection{Axisymmetric formulation}
A direct computation gives
\begin{align*}
\Big(2D(\bm{u}^\nu)\bm{n}\cdot\bm{\tau}\Big)\bm{\tau}
&=\Big(\frac{1}{r}u_\theta^\nu-\partial_r u_\theta^\nu\Big)\bm{e}_\theta
-\Big(\partial_r u_z^\nu+\partial_z u_r^\nu\Big)\bm{e}_z,\\
\Big(\alpha\bm{u}^\nu\cdot\bm{\tau}\Big)\bm{\tau}
&=\alpha u_\theta^\nu\bm{e}_\theta+\alpha u_z^\nu\bm{e}_z.
\end{align*}
Hence the Navier--slip boundary condition \eqref{nsb} is equivalent to
\begin{equation}\label{eq:Navier-slip-cyl-general}
u_r^\nu=0,\qquad
\frac{u_\theta^\nu}{r}-\partial_r u_\theta^\nu
+\alpha u_\theta^\nu=0,\qquad
-(\partial_r u_z^\nu+\partial_z u_r^\nu)+\alpha u_z^\nu=0
\quad\text{on }r=1.
\end{equation}
Since \(u_r^\nu=0\) on the whole boundary, its tangential derivatives vanish there, namely
\[
\partial_\theta u_r^\nu=0,\qquad \partial_z u_r^\nu=0
\qquad\text{on }r=1.
\]
Therefore \eqref{eq:Navier-slip-cyl-general} reduces to
\begin{equation}\label{eq:Navier-slip-cyl}
u_r^\nu=0,\qquad
\partial_r u_\theta^\nu=(1+\alpha)u_\theta^\nu,\qquad
\partial_r u_z^\nu=\alpha u_z^\nu
\qquad\text{on }r=1.
\end{equation}
Then \eqref{3D} takes the form
\begin{equation}\label{eq:NS-cyl-full}
\left\{
\begin{aligned}
&\partial_t u_r^\nu
-\nu\Bigl(\Delta-\frac1{r^2}\Bigr)u_r^\nu
+ \tilde{\bm{u}}^\nu\cdot\tilde{\nabla} u_r^\nu
=\frac{(u_\theta^\nu)^2}{r}-\partial_r p^\nu,
\\[0.4em]
&\partial_t u_\theta^\nu
-\nu\Bigl(\Delta-\frac1{r^2}\Bigr)u_\theta^\nu
+ \tilde{\bm{u}}^\nu\cdot\tilde{\nabla} u_\theta^\nu
= -\frac{u_r^\nu u_\theta^\nu}{r},
\\[0.4em]
&\partial_t u_z^\nu-\nu\Delta u_z^\nu
+ \tilde{\bm{u}}^\nu\cdot\tilde{\nabla} u_z^\nu
= -\partial_z p^\nu,
\\[0.4em]
&\partial_r(r u_r^\nu)+\partial_z (r u_z^\nu)=0,
\end{aligned}
\right.
\end{equation}
supplemented with the boundary condition \eqref{eq:Navier-slip-cyl}.
The corresponding vorticity
$\bm{\omega}^\nu={\rm curl}\,\bm{u}^\nu$ satisfies
\ben\label{vorticity}
\left\{
\begin{aligned}
&\partial_t \omega_r^\nu
- \nu \left(\Delta - \frac{1}{r^2}\right) \omega_r^\nu
+ {\tu}^\nu \cdot \tilde{\nabla} \omega_r^\nu
=(\omega_r^\nu\partial_r+\omega_z^\nu\partial_z)u_r^\nu, \quad&\hbox{in}\,\,\Omega,\\
&\partial_t\omega_\theta^\nu
- \nu \left(\Delta - \frac{1}{r^2}\right) \omega_\theta^\nu
+ {\tu}^\nu \cdot \tilde{\nabla} \omega_\theta^\nu
= \frac{u_r\omega_\theta^\nu}{r}+\frac{\partial_z(u_\theta^\nu)^2}{r},\quad&\hbox{in}\,\,\Omega,\\
&\partial_t \omega_z^\nu- \nu \Delta \omega_z^\nu + {\tu}^\nu \cdot \tilde{\nabla}\omega_z^\nu
= (\omega_r\partial_r+\omega_z\partial_z)u_z^\nu,\quad&\hbox{in}\,\,\Omega,\\
&\omega_r^\nu=-\partial_z u_\theta^\nu, \quad\omega_\theta^\nu=-\alpha u_z^\nu,\quad \omega_z^\nu=(2+\alpha)u_\theta^\nu,\quad&\hbox{on}\,\,\p{\Omega},\\
&\omega_r^\nu(r,z,0)=\omega_{0r}^\nu,\quad\omega_\theta^\nu(r,z,0)=\omega_{0\theta}^\nu,
\quad\omega_z^\nu(r,z,0)=\omega_{0z}^\nu,\quad&\hbox{in}\,\,\Omega.
\end{aligned}
\right.
\een
where
$\omega_r^\nu=-\partial_z u_\theta^\nu,\,\omega_\theta^\nu=\partial_z u_r^\nu-\partial_r u_z^\nu,\,\omega_z^\nu=\frac1r\partial_r(ru_\theta^\nu)$.
\subsection{Function spaces and norms}
\label{subsec:function-spaces}

Let \(\Pi:=\{(r,z):r>1,\ z\in\R\}\) be the meridian half-plane. We use two kinds of norms:
for a set \(\Dc\subset\Omega\) of revolution, \(\|\cdot\|_{L^p(\Dc)}\) is the usual
three-dimensional norm (\(\dd\bm x=r\dd r\dd\theta\dd z\)); for a set \(D\subset\Pi\),
\(\|\cdot\|_{\widetilde{{L^p}}(D)}\) and \(\|\cdot\|_{\widetilde{W^{1,p}}(D)}\) are the \emph{flat} norms with respect to
\(\dd r\dd z\), and for the meridian field \(\tu^\nu=(u_r^\nu,u_z^\nu)\),
\[
\|\tu^\nu\|_{\widetilde{W^{1,p}}(D)}:=\|\tu^\nu\|_{\widetilde{L^p}(D)}+\|\tn\tu^\nu\|_{\widetilde{L^p}(D)},\qquad
\tn=(\partial_r,\partial_z).
\]
If \(\Dc\) is the solid of revolution generated by \(D\), then, since \(r\ge1\),
\begin{equation}\label{eq:flat-vs-3d}
\|h\|_{\widetilde{L^p}(D)}\le(2\pi)^{-1/p}\|h\|_{L^p(\Dc)}\le\|h\|_{L^p(\Dc)} .
\end{equation}
We also write \(\tdiv\,\bm v:=\partial_rv_r+\partial_zv_z\) and
\(\tcurl\,\bm v:=\partial_zv_r-\partial_rv_z\) for planar fields \(\bm v=(v_r,v_z)\). For an
axisymmetric divergence-free \(\uu^\nu\),
\begin{equation}\label{eq:divcurl-id}
\tdiv\,\tu^\nu=-\frac{u_r}{r},\qquad
\tcurl\,\tu^\nu=\omega_\theta^\nu=r\Gamma .
\end{equation}

\subsection{Wall-attached half-discs and a wall-uniformly local seminorm}
\label{subsec:ul-local}

\begin{definition}\label{def:ul}
For $s>0$ and $z_0\in\R$ let
\[
D_s(z_0):=\{(r,z)\in\Pi:(r-1)^2+(z-z_0)^2<s^2\},
\]
the half-disc of radius $s$ centred at the wall point $(1,z_0)$, and let $\Dc_s(z_0)\subset\Omega$
be the solid of revolution it generates. For $1\le p<\infty$ and $R\geq1$ set
\[
\ul{h}_R:=\sup_{z_0\in\R}\|h\|_{L^p(\Dc_R(z_0))}.
\]
This is a wall-attached analogue of the uniformly local spaces of Maekawa--Terasawa \cite{MT}.
\end{definition}

\begin{lemma}\label{lem:ul}
Let \(1\le p<\infty\).
\begin{enumerate}[label=\rm(\roman*)]
\item \emph{(Uniform measure)} $|\Dc_s(z_0)|=:c_s$ is independent of \(z_0\).
\item \emph{(Monotonicity)} $\ul{h}_s\le\ul{h}_t$ for $0<s\le t$.
\item \emph{(Comparison)} $\ul{h}_R\le\|h\|_{L^p(\Omega)}$, and $\ul{h}_R\le c_R^{1/p}\|h\|_{L^\infty(\Omega)}$.
\item \emph{(Fixed windows)} $\Omega\cap B_R\subset\Dc_R(0)$, where $B_R$ is the ball of radius
\(R\) centred at the origin; hence $\|h\|_{L^p(\Omega\cap B_R)}\le\ul{h}_R$.
\end{enumerate}
\end{lemma}

\subsection{Basic inequalities}
\label{subsec:basic-inequalities}

\begin{lemma}[Interpolation inequality for axisymmetric fields, \cite{Liu}]\label{lem:interpolation}
Let $\bm{f}$ be an axisymmetric vector field in $\Omega$. Then there exists an absolute constant $C>0$ such that
\[
\|\bm{f}\|_{L^4(\Omega)}^4
\le C\Bigl( \|\bm{f}\|_{L^2(\Omega)}^2\,\|\nabla\bm{f}\|_{L^2(\Omega)}^2
+ \|\bm{f}\|_{L^2(\Omega)}^4\Bigr).
\]
\end{lemma}

\begin{lemma}[Korn-type inequality, \cite{Liu}]\label{lem:korn}
Assume that \(\bm{u}\) is an incompressible axisymmetric vector field in \(\Omega\) satisfying the Navier-slip boundary condition on \(\partial\Omega\). Then there holds
\[
\|\bm{u}\|_{H^1(\Omega)}
\le C\Bigl( \|\bm{u}\|_{L^2(\Omega)} + \|\bm{D}(\bm{u})\|_{L^2(\Omega)} \Bigr),
\]
where \(C>0\) is an absolute constant.
\end{lemma}

\begin{lemma}[Integration-by-parts formula with Navier-slip boundary condition, \cite{Liu}]\label{lem:integration}
Let \(\bm{f}\) be a divergence-free vector field on \(\Omega\) that verifies
\[
\bm{f}\cdot\bm{n}=0,\qquad
2\bm{D}(\bm{f})\bm{n}\cdot\bm{\tau}+\alpha\,\bm{f}\cdot\bm{\tau}=0
\quad\text{on }\partial\Omega,
\]
and let \(\bm{g}\) be a vector field tangent to \(\partial\Omega\) (i.e. \(\bm{g}\cdot\bm{n}=0\) on \(\partial\Omega\)). Then
\[
\int_{\Omega} \Delta\bm{f}\cdot\bm{g}\,{\rm d}\bm{x}
=
-2\int_{\Omega} \bm{D}(\bm{f}):\bm{D}(\bm{g})\,{\rm d}\bm{x}
-
\alpha\int_{\partial\Omega} (\bm{f}\cdot\bm{\tau})(\bm{g}\cdot\bm{\tau})\,{\rm d}\bm S.
\]
\end{lemma}

\subsection{Iteration lemmas}
\label{subsec:iteration}
\begin{lemma}[Giaquinta's
iteration lemma, \cite{Giaquinta}, \cite{Giusti}]\label{lem:giaquinta}
Let \(0\le\rho_0<\rho_1\) and let \(Z:[\rho_0,\rho_1]\to[0,\infty)\) be \emph{bounded}. Suppose
that there are \(\vartheta\in[0,1)\) and \(A,B,\beta\ge0\) such that
\begin{equation}\label{eq:giaq-hyp}
Z(s)\le\vartheta\,Z(t)+\frac{A}{(t-s)^\beta}+B\qquad\text{for all }\rho_0\le s<t\le\rho_1 .
\end{equation}
Then
\begin{equation}\label{eq:giaq-concl}
Z(\rho_0)\le c(\beta,\vartheta)\Big(\frac{A}{(\rho_1-\rho_0)^\beta}+B\Big).
\end{equation}
\end{lemma}

\begin{lemma}[De Giorgi iteration, \cite{LSU}]\label{giorgi}
Let \(a>0\), \(b>1\) and \(\gamma>1\). Assume that the nonnegative sequence \(\{A_k\}_{k=0}^\infty\) satisfies the recurrence relation
\begin{equation}\label{yasuo1}
A_{k+1}\leq ab^kA_k^\gamma.
\end{equation}
If \(A_0\) satisfies
\begin{equation}\label{yasuo2}
A_0\leq a^{-\frac{1}{\gamma-1}}b^{-\frac{1}{(\gamma-1)^2}},
\end{equation}
then we have
\[
\lim_{k\to\infty}A_k=0.
\]
\end{lemma}

\subsection{Elliptic estimates near the wall}
\label{subsec:near-wall-elliptic}

\begin{lemma}[Reflected div--curl estimate]\label{lem:divcurl}
Let \(1<p<\infty\). There is \(C_p\) such that for every planar field
\(\bm v=(v_r,v_z)\in \widetilde{W^{1,p}}(\Pi)\) with bounded support in \(\overline\Pi\) and \(v_r=0\) on
\(\{r=1\}\),
\[
\|\tn\bm v\|_{\widetilde{L^p}(\Pi)}\le C_p\big(\|\tdiv\,\bm v\|_{\widetilde{L^p}(\Pi)}+\|\tcurl\,\bm v\|_{\widetilde{L^p}(\Pi)}\big).
\]
\end{lemma}

\begin{lemma}[Gagliardo--Nirenberg on half-discs]\label{lem:GN}
Let \(p>2\), \(R\ge1\) and \(\theta:=\frac{p-2}{2(p-1)}\in(0,\frac12)\). There is \(C=C(p,R)\)
such that for all \(z_0\in\R\), \(t\in[R/2,R]\) and \(h\in \widetilde{W^{1,p}}(D_t(z_0))\),
\begin{align}
\|h\|_{\widetilde{L^p}(D_t(z_0))}
&\le C\,\|h\|_{\widetilde{L^2}(D_t(z_0))}^{1-\theta}\,\|h\|_{\widetilde{W^{1,p}}(D_t(z_0))}^{\theta},
\label{eq:GN-p}\\
\|h\|_{\widetilde{L^\infty}(D_t(z_0))}
&\le\|h\|_{C(\overline{D_t(z_0)})}
\le C\,\|h\|_{\widetilde{L^2}(D_t(z_0))}^{\theta}\,\|h\|_{\widetilde{W^{1,p}}(D_t(z_0))}^{1-\theta}.\label{eq:GN-inf}
\end{align}
\end{lemma}
The next proposition is the elliptic core of the trace estimate.

\begin{proposition}[Wall-uniformly local \(W^{1,p}\) bound]\label{prop:ulW1p}
Let \(p>2\) and \(R\ge1\). There is \(C_*=C_*(p,R)\) with the following property. Let \(\uu\in
L^2(\Omega)\) be axisymmetric, divergence-free, with \(u_r=0\) on \(\partial\Omega\), and set
\(\Gamma=\omega_\theta/r\) and
\[
Z(s):=\sup_{z_0\in\R}\|\tu\|_{\widetilde{W^{1,p}}(D_s(z_0))},\qquad s\in[R/2,R].
\]
If \(Z(R)<\infty\), then
\begin{equation}\label{eq:ulW1p}
Z(R/2)\le C_*\big(\|\uu\|_{L^2(\Omega)}+\ul{\Gamma}_R\big).
\end{equation}
\end{proposition}

\subsection{Regularity of the stationary Stokes system}
\label{subsec:stokes-regularity}

Next we focus on the significant results of regularized estimates for elliptic systems defined in the exterior of a cylinder, which pave the way for the higher-order estimates (see \cite{FR}).

\begin{lemma}[Regularity of the stationary Stokes system with Navier-slip boundary conditions]
\label{lem:stokes-navier}
Let \(\Omega\) be the exterior of a cylinder and let \(\alpha\geq0\).
Suppose that \(\bm{u}\in H^1(\Omega)\) is a weak solution of
\begin{equation}
\label{eq:stationary-stokes-navier}
\left\{
\begin{aligned}
-\Delta \bm{u}+\nabla p &= \bm{f},
&&\text{\hbox{in} }\Omega,\\
\nabla\cdot \bm{u} &=0,
&&\text{in }\Omega,\\
\bm{u}\cdot \bm{n} &=0,
&&\text{on }\partial\Omega,\\
2D(\bm{u})\bm{n}\cdot\bm{\tau}+\alpha \bm{u}\cdot\bm{\tau} &=0,
&&\text{on }\partial\Omega,
\end{aligned}
\right.
\end{equation}
where \(\bm{f}\in L^2(\Omega)\). Then
\[
\bm{u}\in H^2(\Omega),
\qquad
\nabla p\in L^2(\Omega),
\]
and
\begin{equation}
\label{eq:stokes-H2-navier}
\|\bm{u}\|_{H^2(\Omega)}
+\|\nabla p\|_{L^2(\Omega)}
\leq
C\left(
\|\bm{f}\|_{L^2(\Omega)}
+\|\bm{u}\|_{L^2(\Omega)}
\right),
\end{equation}
where $C>0$ depends only on $\alpha$ and the uniform
$C^3$-character of $\Omega$.
\end{lemma}

\section{Proof of Theorem \ref{glwp}}
\label{apriori}
\setcounter{equation}{0}
Here we establish the global existence and regularity of strong axisymmetric solutions. This provides the regularity framework for the viscosity-uniform estimates derived in the following sections.
\begin{proof}
{\bf Step 1. Galerkin approximation and the basic energy estimate.}
We first construct a sequence of approximate solutions. Let
$
\{\bm{w}_j\}_{j=1}^{\infty}
\subset H^2(\Omega)
$
be a family of smooth axisymmetric divergence-free vector fields
satisfying the Navier-slip boundary condition and dense in the corresponding
energy space.
There exists a countable basis $\bm{w}_N$ such that
$
X=\mathrm{span}\{\bm{w}_1,\ldots,\bm{w}_N,\ldots\}.
$
We seek
$
\bm{u}_N^\nu(t)=\sum_{j=1}^\infty c_j(t)\bm{w}_j
$
satisfying
\beno
(\partial_t\bm{u}_N^\nu,\bm{w}_j)
+\nu a(\bm{u}_N^\nu,\bm{w}_j)
+b(\bm{u}_N^\nu,\bm{u}_N^\nu,\bm{w}_j)
=0,
\qquad j=1,\ldots,N,\ldots,
\eeno
where
\[
a(\bm{u},\bm{v})
=
2\int_\Omega D(\bm{u}):D(\bm{v})\,{\rm d}\bm{x}
+\alpha\int_{\partial\Omega}
(\bm{u}\cdot\bm{\tau})(\bm{v}\cdot\bm{\tau})\,{\rm d}\bm{S},
\]
and
\[
b(\bm{u},\bm{v},\bm{w})
=
\int_\Omega(\bm{u}\cdot\nabla)\bm{v}\cdot\bm{w}\,{\rm d}\bm{x}.
\]
The initial data are chosen so that
$
\bm{u}_N^\nu(0)\longrightarrow\bm{u}_0^\nu
~\text{in }H^1(\Omega).
$
Since the above system is a finite-dimensional ODE system, it admits a
local solution.

Testing the Galerkin equation with $\bm{u}_N^\nu$ and using
\[
b(\bm{u}_N^\nu,\bm{u}_N^\nu,\bm{u}_N^\nu)=0,
\]
we obtain
\[
\frac12\frac{{\rm d}}{{\rm d}t}
\|\bm{u}_N^\nu\|_{L^2}^2
+\nu a(\bm{u}_N^\nu,\bm{u}_N^\nu)
=0.
\]
Hence, by Lemma \ref{lem:korn}, Young's inequality, and Gronwall's
inequality,
\ben\label{uL2}
\sup_{0\leq t\leq T}
\|\bm{u}_N^\nu(t)\|_{L^2}^2
+
\int_0^T
\|\bm{u}_N^\nu(t)\|_{H^1}^2\,{\rm d}t
\leq C_{\nu,T}.
\een
In particular, the Galerkin solution extends to the whole interval
$[0,T]$.

\medskip
\noindent
{\bf Step 2. Pass to the limit.}
The estimate \eqref{uL2} gives, after extracting a subsequence,
\beno
\bm{u}_N^\nu
&\stackrel{*}{\rightharpoonup}&
\bm{u}^\nu
\qquad\text{in }L^\infty((0,T);L^2(\Omega)),
\\
\bm{u}_N^\nu
&\rightharpoonup&
\bm{u}^\nu
\qquad\text{in }L^2((0,T);H^1(\Omega)).
\eeno
Moreover, the Galerkin equation and \eqref{uL2} imply that
$\{\partial_t\bm{u}_N^\nu\}$ is bounded in a suitable negative
Sobolev space on every bounded subset of $\Omega$.
Since $\Omega$ is unbounded, we apply the Aubin--Lions compactness
lemma locally. For every $R>1$,
\[
H^1(\Omega\cap B_R)
\hookrightarrow\hookrightarrow L^2(\Omega\cap B_R),
\]
and hence, after a diagonal extraction,
\ben\label{local-compact}
\bm{u}_N^\nu\longrightarrow\bm{u}^\nu
\qquad\text{strongly in }
L^2((0,T);L^2(\Omega\cap B_R))
\quad\text{for every }R>1.
\een
Consequently, for every compactly supported smooth divergence-free
test function $\bm{\varphi}$ tangent to the boundary,
\[
\bm{u}_N^\nu\otimes\bm{u}_N^\nu
\longrightarrow
\bm{u}^\nu\otimes\bm{u}^\nu
\]
strongly in $L^1$ on the support of $\bm{\varphi}$. We may therefore
pass to the limit in the Galerkin formulation and obtain
\ben\label{weakNS}
(\bm{u}_0^\nu,\bm{\varphi}(0))&=&-\int_0^T(\bm{u}^\nu,\partial_t\bm{\varphi})\,{\rm d}t
+2\nu\int_0^T\int_\Omega
D(\bm{u}^\nu):D(\bm{\varphi})\,{\rm d}\bm{x}{\rm d}t
\notag\\
&&+\alpha\nu\int_0^T\int_{\partial\Omega}
(\bm{u}^\nu\cdot\bm{\tau})
(\bm{\varphi}\cdot\bm{\tau})\,{\rm d}\bm{S}{\rm d}t
-\int_0^T\int_\Omega
(\bm{u}^\nu\otimes\bm{u}^\nu):\nabla\bm{\varphi}
\,{\rm d}\bm{x}{\rm d}t.
\een
Thus $\bm{u}^\nu$ is an axisymmetric weak solution with initial
datum $\bm{u}_0^\nu$. The energy estimate \eqref{uL2} passes to the
limit by weak lower semicontinuity.

\medskip
\noindent
{\bf Step 3. Estimate of the time derivative.}
We next improve the regularity of the weak solution. Since
$\bm{u}_0^\nu\in H^2(\Omega)$ satisfies the compatibility
conditions, the equation at $t=0$
gives
\[
\bm{u}_t^\nu(0)
=
\mathbb{P}
\left[
\nu\Delta\bm{u}_0^\nu
-(\bm{u}_0^\nu\cdot\nabla)\bm{u}_0^\nu
\right]
\in L^2(\Omega),
\]
where $\mathbb{P}$ denotes the Helmholtz projection associated with
the impermeability condition. Indeed, by Lemma
\ref{lem:interpolation},
\[
\|(\bm{u}_0^\nu\cdot\nabla)\bm{u}_0^\nu\|_{L^2}
\leq
C\|\bm{u}_0^\nu\|_{H^2}^2.
\]

We now differentiate the equation with respect to time. This
calculation can be justified rigorously by time difference quotients
(or, equivalently, by first performing it for a regularized
approximation and then passing to the limit). We obtain
\[
\partial_t^2\bm{u}^\nu
-\nu\Delta\partial_t\bm{u}^\nu
+(\bm{u}^\nu\cdot\nabla\bm{u}^\nu)_t
=
-\nabla p_t.
\]
The field $\partial_t\bm{u}^\nu$ is divergence-free and satisfies
the homogeneous Navier-slip boundary condition.
Testing with \(\partial_t{\bm{u}^\nu}\) and using Lemma \ref{lem:integration}, we have
\ben\label{ut-H1}
&&\f12\f{{\rm d}}{{\rm d}t}\|\partial_t{\bm{u}^\nu}\|_{L^2}^2
+2\nu\int_{\Omega}|\bm{D}(\partial_t{\bm{u}^\nu})|^2{\rm d}\bm{x}
+\alpha\nu\int_{\partial\Omega}|\partial_t{\bm{u}^\nu}\cdot\bm{\tau}|^2{\rm d}\bm{S}\notag\\
&=&-\int_{\Omega}\left(\bm{u}^\nu\cdot\nabla\bm{u}^\nu\right)_t\cdot\partial_t{\bm{u}^\nu}{\rm d}\bm{x}.
\een
For the nonlinear term, by integration by parts, we use Lemma \ref{lem:interpolation} and Lemma \ref{lem:korn} to get
\beno
\int_{\Omega}\left(\bm{u}^\nu\cdot\nabla\bm{u}^\nu\right)_t\cdot\partial_t{\bm{u}^\nu}{\rm d}\bm{x}
&=&\sum\limits_{i,j=1}^{3}\int_{\Omega}\partial_t\left(\bm{u}_{N,i}\partial_i\bm{u}_{N,j}\right)\partial_t\bm{u}_{N,j}{\rm d}\bm{x}\\
&=&\sum\limits_{i,j=1}^{3}\int_{\Omega}\partial_t\bm{u}_{N,i}\partial_i\bm{u}_{N,j}\partial_t\bm{u}_{N,j}{\rm d}\bm{x}+\sum\limits_{i,j=1}^{3}\int_{\Omega}\bm{u}_{N,i}\partial_i\partial_t\bm{u}_{N,j}\partial_t\bm{u}_{N,j}{\rm d}\bm{x}\\
&=&\int_{\Omega}\partial_t{\bm{u}^\nu}\cdot\nabla\bm{u}^\nu\cdot\partial_t{\bm{u}^\nu}{\rm d}\bm{x}+\f{1}{2}\int_{\Omega}\bm{u}^\nu\cdot\nabla|\partial_t{\bm{u}^\nu}|^2{\rm d}\bm{x}\\
&=&\int_{\Omega}\partial_t{\bm{u}^\nu}\cdot\nabla\bm{u}^\nu\cdot\partial_t{\bm{u}^\nu}{\rm d}\bm{x}\\
&\leq&\|\nabla\bm{u}^\nu\|_{L^2}\|\partial_t{\bm{u}^\nu}\|_{L^4}^2\\
&\leq&\|\nabla\bm{u}^\nu\|_{L^2}\left(\|\partial_t{\bm{u}^\nu}\|_{L^2}\|\partial_t{\bm{u}^\nu}\|_{H^1}+\|\partial_t{\bm{u}^\nu}\|_{L^2}^2\right)\\
&\leq&C\|\nabla\bm{u}^\nu\|_{L^2}\left(\|\partial_t{\bm{u}^\nu}\|_{L^2}^2+\|\partial_t{\bm{u}^\nu}\|_{L^2}\|\bm{D}(\partial_t{\bm{u}^\nu})\|_{L^2}\right)\\
&\leq&\nu\|\bm{D}(\partial_t{\bm{u}^\nu})\|_{L^2}^2+C\left(1+\|\nabla\bm{u}^\nu\|_{L^2}^2\right)\|\partial_t{\bm{u}^\nu}\|_{L^2}^2,
\eeno
where we apply Young's inequality to absorb \(\|\bm{D}(\partial_t{\bm{u}^\nu})\|_{L^2}^2\).
Inserting the above estimate into \eqref{ut-H1}, we obtain
\beno
&&\f{{\rm d}}{{\rm d}t}\|\partial_t{\bm{u}^\nu}\|_{L^2}^2
+2\nu\int_{\Omega}|\bm{D}(\partial_t{\bm{u}^\nu})|^2{\rm d}\bm{x}
+2\alpha\nu\int_{\partial\Omega}|\partial_t{\bm{u}^\nu}\cdot\bm{\tau}|^2{\rm d}\bm{S}\notag\\ &\leq&C\bigl(1+\|\nabla\bm{u}^\nu\|_{L^2}^2\bigr)\|\partial_t{\bm{u}^\nu}\|_{L^2}^2.
\eeno
Since
$
\int_0^T\|\nabla\bm{u}^\nu(t)\|_{L^2}^2\,{\rm d}t
\leq C_{\nu,T},
$
Gronwall's inequality yields
\ben\label{ut-L2-new}
\|\partial_t\bm{u}^\nu\|_{L^\infty(0,T;L^2)}^2
+
\nu\|\bm{D}(\partial_t\bm{u}^\nu)\|_{L^2(0,T;L^2)}^2
\leq C_{\nu,T}.
\een
By Lemma \ref{lem:korn},
\ben\label{ut-H1-new}
\partial_t\bm{u}^\nu
\in L^2((0,T);H^1(\Omega))
\cap L^\infty((0,T);L^2(\Omega)).
\een

\medskip
\noindent
{\bf Step 4. Uniform $H^1$ bound.}
We now test the equation with $\partial_t\bm{u}^\nu$.
Taking inner product with the Galerkin equation by $\partial_t{\bm{u}^\nu}$ and integrating by parts, we get
\beno
&&\|\partial_t{\bm{u}^\nu}\|_{L^2}^2+2\nu\f{{\rm d}}{{\rm d}t}\|\bm{D}(\bm{u}^\nu)\|_{L^2}^2
+\alpha\nu\f{{\rm d}}{{\rm d}t}\int_{\partial\Omega}|\bm{u}^\nu\cdot\bm{\tau}|^2{\rm d}\bm{S}\notag\\
&=&\int_{\Omega}\bm{u}^\nu\cdot\nabla\partial_t{\bm{u}^\nu}\cdot\bm{u}^\nu{\rm d}\bm{x}\notag\\
&\leq&\|\bm{u}^\nu\|_{L^4}^2\|\nabla\partial_t{\bm{u}^\nu}\|_{L^2}\notag\\
&\leq&(\|\bm{u}^\nu\|_{L^2}\|\bm{u}^\nu\|_{H^1}+\|\bm{u}^\nu\|_{L^2}^2)\|\nabla\partial_t{\bm{u}^\nu}\|_{L^2}\notag\\
&\leq&(\|\bm{u}^\nu\|_{L^2}\|\bm{u}^\nu\|_{H^1}+\|\bm{u}^\nu\|_{L^2}^2)\|\nabla\partial_t{\bm{u}^\nu}\|_{L^2},
\eeno
which implies
\ben\label{u-H1}
&&\|\partial_t{\bm{u}^\nu}\|_{L^2}^2+2\nu\f{{\rm d}}{{\rm d}t}\|\bm{D}(\bm{u}^\nu)\|_{L^2}^2
+\alpha\nu\f{{\rm d}}{{\rm d}t}\int_{\partial\Omega}|\bm{u}^\nu\cdot\bm{\tau}|^2{\rm d}\bm{S}\notag\\
&\leq&\left(\|\bm{u}^\nu\|_{L^2}\|\bm{u}^\nu\|_{H^1}+\|\bm{u}^\nu\|_{L^2}^2\right)\|\nabla\partial_t{\bm{u}^\nu}\|_{L^2}\notag\\
&\leq&C\Big[\|\bm{u}^\nu\|_{L^2}\left(\|\bm{u}^\nu\|_{L^2}+\|\bm{D}\bm{u}^\nu\|_{L^2}\right)+\|\bm{u}^\nu\|_{L^2}^2\Big]\|\nabla\partial_t{\bm{u}^\nu}\|_{L^2}
\notag\\
&\leq&C\|\bm{u}^\nu\|_{L^2}^2\|\nabla\partial_t{\bm{u}^\nu}\|_{L^2}+C\|\bm{u}^\nu\|_{L^2}\|\bm{D}\bm{u}^\nu\|_{L^2}\|\nabla\partial_t{\bm{u}^\nu}\|_{L^2}.
\een
Combining this estimate with \eqref{uL2} and
\eqref{ut-H1-new}, and integrating in time, we obtain
\[
\sup_{0\leq t\leq T}
\|\bm{D}(\bm{u}^\nu(t))\|_{L^2}^2
\leq C_{\nu,T}.
\]
Hence Lemma \ref{lem:korn} gives
\ben\label{u-H1-new}
\sup_{0\leq t\leq T}
\|\bm{u}^\nu(t)\|_{H^1}
\leq C_{\nu,T}.
\een

Furthermore, from
$
\bm{u}^\nu\in L^2(0,T;H^1),
~
\partial_t\bm{u}^\nu\in L^2(0,T;H^1),
$
we have
\ben\label{CH1}
\bm{u}^\nu\in C([0,T];H^1(\Omega)).
\een

\medskip
\noindent
{\bf Step 5. $H^2$ regularity of the limit solution.}
For almost every $t\in(0,T)$, the pair
$(\bm{u}^\nu(t),p^\nu(t))$ satisfies
system \eqref{eq:stationary-stokes-navier}.
The key argument is to bound the nonlinear term \(\|(\bm{u}^\nu\cdot\nabla)\bm{u}^\nu\|_{L^2}\).
Using H\"{o}lder's inequality, we know
\beno
\|(\bm{u}^\nu\cdot\nabla)\bm{u}^\nu\|_{L^2}
&\leq&\|\bm{u}^\nu\|_{L^4}\|\nabla\bm{u}^\nu\|_{L^4}\\
&\leq&\left(\|\bm{u}^\nu\|_{L^2}^{\f12}\|\nabla\bm{u}^\nu\|_{L^2}^{\f12}+\|\bm{u}^\nu\|_{L^2}\right)
\left(\|\nabla\bm{u}^\nu\|_{L^2}^{\f12}\|\nabla^2\bm{u}^\nu\|_{L^2}^{\f12}+\|\nabla\bm{u}^\nu\|_{L^2}\right)\\
&\leq&\f12\|\nabla^2\bm{u}^\nu\|_{L^2}+\|\nabla\bm{u}^\nu\|_{L^2}^2.
\eeno
Applying Lemma \ref{lem:stokes-navier}, we
obtain from \eqref{ut-L2-new} and \eqref{u-H1-new} that
\ben\label{u-H2-new}
\operatorname*{ess\,sup}_{0\leq t\leq T}
\|\bm{u}^\nu(t)\|_{H^2}
\leq C_{\nu,T}.
\een
In particular,
\[
\bm{u}^\nu\in L^\infty((0,T);H^2(\Omega)).
\]

\medskip
\noindent
{\bf Step 6. Continuity of $\partial_t\bm{u}^\nu$ in $L^2$.}
Set
$
\bm{v}=\partial_t\bm{u}^\nu.
$
Then $\bm{v}$ satisfies
\beno
\partial_t\bm{v}
-\nu\Delta\bm{v}
+(\bm{u}^\nu\cdot\nabla)\bm{v}
+(\bm{v}\cdot\nabla)\bm{u}^\nu
=
-\nabla p_t.
\eeno
By \eqref{ut-H1-new},
$
\bm{v}\in L^2((0,T);H^1(\Omega)).
$
Moreover, \eqref{u-H2-new} and the interpolation inequality imply
that the nonlinear terms in the equation for $\bm{v}$ belong to
$L^2((0,T);H^{-1}(\Omega))$. Hence
$
\partial_t\bm{v}
\in L^2((0,T);H^{-1}(\Omega)).
$
The Lions--Magenes theorem therefore yields
\ben\label{ut-cont}
\partial_t\bm{u}^\nu
\in C([0,T];L^2(\Omega)).
\een

\medskip
\noindent
{\bf Step 7. Continuity in $H^2$.}
We first show that
\ben\label{CL2}
(\bm{u}^\nu\cdot\nabla)\bm{u}^\nu
\in C([0,T];L^2(\Omega)^3).
\een
Let $t,s\in[0,T]$ and set
$
\bm{w}=\bm{u}^\nu(t)-\bm{u}^\nu(s).
$
Then
\beno
(\bm{u}^\nu(t)\cdot\nabla)\bm{u}^\nu(t)
-(\bm{u}^\nu(s)\cdot\nabla)\bm{u}^\nu(s)
=
(\bm{w}\cdot\nabla)\bm{u}^\nu(t)
+
(\bm{u}^\nu(s)\cdot\nabla)\bm{w}.
\eeno
Using Lemma \ref{lem:interpolation}, the uniform bound
\eqref{u-H2-new}, and \eqref{CH1}, we obtain
\beno
\|(\bm{w}\cdot\nabla)\bm{u}^\nu(t)\|_{L^2}
&\leq&
\|\bm{w}\|_{L^4}
\|\nabla\bm{u}^\nu(t)\|_{L^4}
\longrightarrow0,
\\
\|(\bm{u}^\nu(s)\cdot\nabla)\bm{w}\|_{L^2}
&\leq&
\|\bm{u}^\nu(s)\|_{L^4}
\|\nabla\bm{w}\|_{L^4}
\longrightarrow0
\eeno
as $t\to s$. For the second limit we used the interpolation estimate
\[
\|\nabla\bm{w}\|_{L^4}
\leq
C\|\nabla\bm{w}\|_{L^2}^{1/2}
\|\nabla^2\bm{w}\|_{L^2}^{1/2}
+
C\|\nabla\bm{w}\|_{L^2},
\]
together with $\bm{w}\to0$ in $H^1$ and the uniform $H^2$ bound.
This proves \eqref{CL2}.

\eqref{ut-cont} and \eqref{CL2} imply that
\ben\label{F}
\bm{F}(t)
:=
-\partial_t\bm{u}^\nu(t)
-(\bm{u}^\nu(t)\cdot\nabla)\bm{u}^\nu(t)
\in C([0,T];L^2(\Omega)^3).
\een
For any $t,s\in[0,T]$, the difference
$
\bm{w}
=
\bm{u}^\nu(t)-\bm{u}^\nu(s)
$
satisfies
\beno
\left\{
\begin{aligned}
-\nu\Delta\bm{w}+\nabla\pi=
\bm{F}(t)-\bm{F}(s),
&&\text{\hbox{in} }\Omega,\\
\nabla\cdot\bm{w}=0,
&&\text{\hbox{in} }\Omega,\\
\bm{w}\cdot\bm{n}=0,
&&\text{\hbox{on} }\partial\Omega,\\
2D(\bm{w})\bm{n}\cdot\bm{\tau}
+\alpha\bm{w}\cdot\bm{\tau}=0
&&\text{\hbox{on} }\partial\Omega.
\end{aligned}
\right.
\eeno
Therefore, Lemma \ref{lem:stokes-navier} gives
\[
\|\bm{u}^\nu(t)-\bm{u}^\nu(s)\|_{H^2}
\leq
C_\nu
\left(
\|\bm{F}(t)-\bm{F}(s)\|_{L^2}
+
\|\bm{u}^\nu(t)-\bm{u}^\nu(s)\|_{L^2}
\right).
\]
The right-hand side tends to zero as $t\to s$ by
\eqref{CH1} and \eqref{F}. Hence
\ben\label{CH2}
\bm{u}^\nu\in C([0,T];H^2(\Omega)).
\een
Finally, uniqueness follows from the standard energy estimate applied to the
difference of two strong solutions. This completes the proof.
\end{proof}

\section{A uniform $L^\infty$ estimate for the swirl}\label{sec:swirl}
\label{inviscid limit}
\setcounter{equation}{0}
Set $\Upsilon:=ru_\theta^\nu$. Multiplying the $u_\theta^\nu$--equation by $r$ yields
\ben\label{eq:upeq}
\partial_t\Upsilon+\tilde{\bm{u}}^\nu\cdot\tilde{\nabla}\Upsilon-\nu\Delta\Upsilon+\frac{2\nu}{r}\partial_r\Upsilon=0,
\een
with the boundary condition
\ben\label{bound}
\partial_n\Upsilon=-(2+\alpha)\Upsilon \quad\text{on }\partial\Omega.
\een
\begin{proposition}\label{prop:swirl}
Let $\bm{u}^\nu$ be a smooth axisymmetric solution on $[0,T]$. For every
$p\in(2,\infty]$ and $t\in[0,T]$,
\ben\label{eq:swirlLp}
\|ru_\theta^\nu(t)\|_{L^p}\leq\|ru_{0\theta}^\nu\|_{L^p}.
\een
\end{proposition}

\begin{proof}
\textbf{Case 1. $2<p<\infty$}\par\medskip
It suffices to use classical $L^p$ estimates to obtain the conclusion.  Multiplying \eqref{eq:upeq}
by $\phi:=\Upsilon|\Upsilon|^{p-2}$ and integrating over $\Omega$ gives
\ben\label{GA}
\frac1p\frac{{\rm d}}{{\rm d}t}\|\Upsilon\|_{L^p}^p-\nu\int_{\Omega}\Delta\Upsilon\phi{\rm d}\bm{x}+\frac{2\nu}{r}\int_{\Omega}\partial_r\Upsilon\phi{\rm d}\bm{x}=0,
\een
since
$\int_{\Omega}(\tilde{\bm{u}}^\nu\cdot\tilde{\nabla}\Upsilon)\phi {\rm d}\bm{x}=\frac1p\int_{\Omega}\tilde{\bm{u}}^\nu\cdot\tilde{\nabla}|\Upsilon|^p {\rm d}\bm{x}=0$.
By integration by parts in cylinder coordinates, recalling \eqref{bound},
\beno
&&-\nu\int_{\Omega}\Delta\Upsilon\phi{\rm d}\bm{x}\\
&=&-\nu\int_{\Omega}\left(\partial_r^2+\frac1r\partial_r+\partial_z^2\right)\Upsilon\cdot|\Upsilon|^{p-2}\Upsilon
r{\rm d}r{\rm d}z\\
&=&\nu\int_{\Omega}\partial_r\Upsilon\partial_r(r|\Upsilon|^{p-2}\Upsilon
){\rm d}r{\rm d}z-\nu\int_{\Omega}\partial_r\Upsilon|\Upsilon|^{p-2}\Upsilon
{\rm d}r{\rm d}z\\
&&+\nu\int_{\Omega}\partial_z\Upsilon\partial_z(|\Upsilon|^{p-2}\Upsilon
)r{\rm d}r{\rm d}z-\nu\int_{-\infty}^{+\infty}\Big(r\partial_r\Upsilon|\Upsilon|^{p-2}\Upsilon\Big)\Bigm|^{r=\infty}_{r=1}{\rm d}z\\
&=&\nu\int_{\Omega}\partial_r\Upsilon\partial_r\Big(|\Upsilon|^{p-2}\Upsilon
\Big)r{\rm d}r{\rm d}z+\nu\int_{\Omega}\partial_z\Upsilon\partial_z(|\Upsilon|^{p-2}\Upsilon
)r{\rm d}r{\rm d}z+\nu\int_{-\infty}^{+\infty}(2+\alpha)|\Upsilon|^{p}{\rm d}z\\
&=&\nu(p-1)\int_{\Omega}|\Upsilon|^{p-2}|\tilde{\nabla}\Upsilon|^2 r{\rm d}r{\rm d}z+\nu\int_{-\infty}^{+\infty}(2+\alpha)|\Upsilon|^{p}{\rm d}z.
\eeno
and
\beno
\frac{2\nu}{r}\int_{\Omega}\partial_r\Upsilon\phi{\rm d}\bm{x}
&=&\int_{\Omega}2\nu\partial_r\Upsilon|\Upsilon|^{p-2}\Upsilon{\rm d}r{\rm d}z\\
&=&\frac{2\nu}{p}\int_{\Omega}\partial_r|\Upsilon|^{p}{\rm d}r{\rm d}z\\
&=&\frac{2\nu}{p}\int_{-\infty}^{+\infty}|\Upsilon|^{p}\bigm|^{r=\infty}_{r=1}{\rm d}z\\
&=&-\frac{2\nu}{p}\int_{-\infty}^{+\infty}|\Upsilon|^{p}{\rm d}z.
\eeno
Inserting the above estimates into \eqref{GA}, we know
\ben\label{eq:upident}
\frac1p\frac{{\rm d}}{{\rm d}t}\|\Upsilon\|_{L^p}^p
+\nu(p-1)\!\int_\Omega|\Upsilon|^{p-2}|\tilde{\nabla}\Upsilon|^2{\rm d}\bm{x}
+\nu\Big(\underbrace{\tfrac{2(p-1)}{p}+\alpha}_{>\,0\ \forall\,p>1,\ \alpha\ge0}\Big)\!\int_{\partial\Omega}|\Upsilon|^{p}{\rm d}\bm{S}=0.
\een
The boundary coefficient is positive, so $\frac{{\rm d}}{{\rm d}t}\|\Upsilon\|_{L^p}^p\leq0$, giving
$
\|ru_\theta^\nu(t)\|_{L^p}\leq\|ru_{0\theta}^\nu\|_{L^p}.
$
\vspace{0.5em}

Letting $p\to\infty$ in the above estimates also yields
the $L^\infty$ bound. However, this requires the additional
assumption
$ru_{0\theta}^\nu\in L^{p_0}(\Omega)\cap L^\infty(\Omega)$
for some $2<p_0<\infty$.
To avoid this additional finite-exponent integrability
assumption, we prove the
$L^\infty$ estimate directly by a comparison argument.
\medskip\\
\textbf{Case 2. $p=\infty$}\par\medskip
Set
\[
    \Phi:=\|ru_{0\theta}^\nu\|_{L^\infty(\Omega)},\qquad
    a:=\frac{\Phi}{r},\qquad q:=u_\theta^\nu-a,
\]
then $q_+=\max{\{q,0\}}.$ Since
\[
    \Delta a=\frac{a}{r^2},\qquad
    \tu^\nu\cdot\tilde{\nabla} a=-\frac{u_r^\nu}{r}a,\qquad
    \partial_n a=\Phi\quad\text{on }\partial\Omega,
\]
using $\eqref{eq:Navier-slip-cyl}-\eqref{eq:NS-cyl-full}$, it yields
\begin{equation}\label{eq:swirl-comparison}
\left\{
\begin{array}{ll}
    \partial_tq+\tu^\nu\cdot\tilde{\nabla} q-\nu\Delta q
    +\left(\frac{\nu}{r^2}+\frac{u_r^\nu}{r}\right)q=0,
       \quad&\hbox{in}\,\,\Omega,\\[0.3em]
    \partial_nq+(1+\alpha)q=-(2+\alpha)\Phi,
       \quad&\hbox{on}\,\,\partial\Omega,\\[0.3em]
    q(\bm x, 0)=u_{0\theta}^\nu-a\le0
        \quad&\hbox{in}\,\,\Omega.
\end{array}
\right.
\end{equation}
For $L\ge2$, we choose a radial $\eta_L\in C_0^\infty(B_{2L})$ such that
\[
    0\le\eta_L\le1,\qquad
    \eta_L=1\ \text{on }B_L,\qquad
    |\tilde\nabla\eta_L|\le\frac{C}{L},
\]
here $B_L=\{x\in\mathbb R^3:|x|<L\}$, as in Lemma~\ref{lem:ul} (iv). Testing \eqref{eq:swirl-comparison} with $\eta_L^2q_+$, integrating by parts and using
$\nabla\cdot\bm u^\nu=0$, we obtain,
\begin{align}
    &\frac12\frac{{\rm d}}{{\rm d}t}\int_\Omega\eta_L^2q_{+}^2\,{\rm d}\bm x
      +\nu\int_\Omega\Big[\eta_L^2|\tilde\nabla q_{+}|^2\,{\rm d}\bm x+\frac{\eta_L^2q_{+}^2}{r^2}\Big]\,{\rm d}\bm x
    +\nu\int_{\partial\Omega}\eta_L^2
    \bigl[(1+\alpha)q_{+}^2+(2+\alpha)\Phi q_{+}\bigr]\,{\rm d}\bm S\notag\\
\quad=&
      -\int_\Omega\frac{u_r^\nu}{r}\eta_L^2q_{+}^2\,{\rm d}\bm x
      +\int_\Omega\eta_L
        (\tu^\nu\cdot\tilde\nabla\eta_L)q_{+}^2\,{\rm d}\bm x
      -2\nu\int_\Omega\eta_Lq_{+}\,
        \tilde\nabla q_{+}\cdot\tilde\nabla\eta_L\,{\rm d}\bm x.
    \label{eq:swirl-cutoff}
\end{align}
By H\"older's and Young's inequalities,
\begin{align*}
    -\int_\Omega\frac{u_r^\nu}{r}\eta_L^2q_{+}^2\,{\rm d}\bm x
    &\le
    \left\|\frac{u_r^\nu}{r}\right\|_{L^\infty}
    \|\eta_Lq_{+}\|_{L^2}^2,\\
    \left|\int_\Omega\eta_L
    (\tu^\nu\cdot\tilde\nabla\eta_L)q_{+}^2\,{\rm d}\bm x\right|
    &\le
    \frac{C}{L}\|\tu^\nu\|_{L^\infty}\|q_{+}\|_{L^2}^2,\\
    2\nu\left|\int_\Omega\eta_Lq_{+}\,
    \tilde\nabla q_{+}\cdot\tilde\nabla\eta_L\,{\rm d}\bm x\right|
    &\le
    \frac{\nu}{2}\|\eta_L\tilde\nabla q_{+}\|_{L^2}^2
    +\frac{C\nu}{L^2}\|q_{+}\|_{L^2}^2.
\end{align*}
Recalling that $$\nu\int_\Omega\frac{\eta_L^2q_{+}^2}{r^2}\,{\rm d}\bm x
,~\nu\int_{\partial\Omega}\eta_L^2
    \bigl[(1+\alpha)q_{+}^2+(2+\alpha)\Phi q_{+}\bigr]\,{\rm d}\bm S$$ are positive terms due to $\alpha\geq0$, it shows
\begin{align}
    \frac12\frac{{\rm d}}{{\rm d}t}\|\eta_Lq_{+}\|_{L^2}^2
    +\frac{\nu}{2}\|\eta_L\tilde\nabla q_{+}\|_{L^2}^2
   \le
    \left\|\frac{u_r^\nu}{r}\right\|_{L^\infty}
    \|\eta_Lq_{+}\|_{L^2}^2+
    C\left(\frac{\|\tu^\nu\|_{L^\infty}}{L}
    +\frac{\nu}{L^2}\right)\|q_{+}\|_{L^2}^2.
    \label{eq:swirl-cutoff-estimate}
\end{align}
Theorem~\ref{glwp} ensures that
\ben\label{eq:regularity}
    u_\theta^\nu\in
    C([0,T];H^2(\Omega))\cap C^1([0,T];L^2(\Omega)),
    \qquad \bm u^\nu\in L^\infty(\Omega\times(0,T)).
\een
Since
\[
    0\le q_+\le|u_\theta^\nu|,\qquad
    \|q_+(t)-q_+(s)\|_{L^2}
    \le\|u_\theta^\nu(t)-u_\theta^\nu(s)\|_{L^2},
\]
we have
\ben\label{q+}
    q_+\in C([0,T];L^2(\Omega)\cap C(\Om)),\qquad
    \sup_{0\le t\le T}\|q_+(t)\|_{L^2}
    \le\sup_{0\le t\le T}\|u_\theta^\nu(t)\|_{L^2}<\infty.
\een
By \eqref{eq:regularity} and \eqref{q+}, integrating \eqref{eq:swirl-cutoff-estimate} and using $q_+(\bm x,0)=0$ gives
\[
    \frac12\|\eta_Lq_{+}(t)\|_{L^2}^2
    \le
    \int_0^t
    \left\|\frac{u_r^\nu(s)}{r}\right\|_{L^\infty}
    \|\eta_Lq_{+}(s)\|_{L^2}^2\,{\rm d}s
    +\frac{C_{\nu,T}}{L},
\]
where $C_{\nu,T}$ is independent of $L$.
Letting $L\to\infty$, we obtain
\[
    \|q_{+}(t)\|_{L^2}^2
    \le
    2\int_0^t
    \left\|\frac{u_r^\nu(s)}{r}\right\|_{L^\infty}
    \|q_{+}(s)\|_{L^2}^2\,{\rm d}s.
\]
Due to \eqref{eq:regularity}, $\frac {u_r^\nu}{r}\in L^\infty(\Omega\times(0,T))$, Gronwall's inequality
yields $q_+(t)=0$ for all $t\in[0,T]$, hence $u_\theta^\nu(t)\le\frac\Phi r$.
The same argument applied to $-u_\theta^\nu$, with $\tu^\nu$ fixed,
gives $-u_\theta^\nu(t)\le\frac\Phi r$. Thus,
\[
    |ru_\theta^\nu(t)|\le\Phi
    \quad\text{\ in }\,\,\Omega\times[0,T],
\]
which proves
$
\|ru_\theta^\nu(t)\|_{L^\infty}\leq\|ru_{0\theta}^\nu\|_{L^\infty}.
$
\end{proof}

\section{The local $L^p$ estimate for $\Gamma=w_\theta^\nu/r$}\label{sec:gamma}
By \eqref{vorticity} and $r=1$ on $\partial\Omega$, the wall value is $\Gamma|_{\partial\Omega}=-\alpha u^\nu_z$. The
quantity $\Gamma:=w_\theta^\nu/r$ solves
\begin{equation}\label{eq:gamma}
P\Gamma:=\partial_t\Gamma+\tilde{\bm{u}}^\nu\cdot\tilde{\nabla}\Gamma-\nu\mathcal L\Gamma=S,\qquad
\mathcal L=\partial_{rr}+\partial_{zz}+\tfrac3r\partial_r,\qquad
S=\frac{\partial_z(u^\nu_\theta)^2}{r^2},
\end{equation}
with $\Gamma|_{t=0}=w_{0\theta}^\nu/r=:\Gamma_0$. Since $r\ge1$ on $\overline\Omega$, the operator
$P=\partial_t+\tilde{\bm{u}}^\nu\cdot\tilde{\nabla}-\nu\mathcal L$ is \emph{uniformly parabolic} on $\Omega$, with bounded coefficients--notably $\tilde{\bm{u}}^\nu\in L^\infty(\Omega)$ thanks to the a priori estimate $\bm{u}^\nu\in H^2(\Omega)$.
By linearity in $\Gamma$, we split $\Gamma$ according
to its two data:
\begin{gather}
\Gamma=\Gamma_1+\Gamma_2, \label{eq:split} \\
P\Gamma_1=S,\quad \Gamma_1|_{\partial\Omega}=-\alpha u^\nu_z,\quad \Gamma_1|_{t=0}=0, \quad \text{(source + wall part)} \label{eq:gamma1} \\
P\Gamma_2=0,\quad \Gamma_2|_{\partial\Omega}=0,\quad \Gamma_2|_{t=0}=\Gamma_0. \quad \text{(initial part)} \label{eq:gamma2}
\end{gather}
 Throughout we set
\begin{equation}\label{eq:Lambda}
\Lambda:=\alpha\,\|u^\nu_z\|_{L^\infty(\partial\Omega\times(0,T))}\ (\ge0),\qquad
X:=\esssup_{0<t<T}\ul{\Gamma(t)}_1 .
\end{equation}
Both are finite at fixed $\nu$: $\Lambda$ by Theorem \ref{glwp}, and $X$ by
\eqref{eq:X-first} below. Their $\nu$-uniform estimate is the content of the following proposition.
\begin{proposition}\label{prop:master}
Under the assumptions of Theorem~\ref{thm:main},
let $\bm u^\nu$ be the solutions given by
Theorem~\ref{glwp}. Then there is a constant $C_1$, independent of $\nu\in(0,1]$, such that
\[
X\le C_1,\qquad \Lambda\le C_1.
\]
\end{proposition}

The proof combines three lemmas: a global bound for $\Gamma_2$
(Lemma~\ref{lem:g2}), a pointwise bound for $\Gamma_1$ with a threshold independent of
$\Lambda$ (Lemma~\ref{lem:g1}), and a trace estimate bounding $\Lambda$ by $\varepsilon X$
plus the energy (Lemma~\ref{lem:trace}).
\subsection{The initial part}

\begin{lemma}\label{lem:g2}
If $\Gamma_0\in L^p(\Omega)$ for any $p>2$, then there holds
$
\|\Gamma_2(t)\|_{L^p(\Omega)}\leq\|\Gamma_0\|_{L^p(\Omega)}
$
for every $t\in[0,T]$.
\end{lemma}
\begin{proof}
Multiplying $P\Gamma_2=0$ by $\Gamma_2|\Gamma_2|^{p-2}$ and integrating over $\Omega$, we get
\beno
\frac1p\frac{{\rm d}}{{\rm d}t}\|\Gamma_2\|_{L^p}^p
+\nu(p-1)\!\int_{\Omega}|\Gamma_2|^{p-2}|\tilde{\nabla}\Gamma_2|^2{\rm d}\bm{x}=0,
\eeno
which is guaranteed by the fact that $\Gamma_2|_{\partial\Omega}=0$ and the divergence-free condition.
Thus, $\frac{{\rm d}}{{\rm d}t}\|\Gamma_2\|_{L^p}^p\leq0$, giving the claim.
\end{proof}
\subsection{The source--wall part: De Giorgi iteration}
\begin{lemma}\label{lem:g1}
Suppose that $\bm{u}^\nu$ is a smooth axisymmetric solution to system $\eqref{3D}-\eqref{nsb}$, if in addition, for any $8<q\leq\infty$, $\|ru_{0\theta}^\nu\|_{L^{q}}=O(\nu^{\frac12-\frac1q})$. Then there holds
\[
|\Gamma_1(\bm{x},t)|\le\Lambda+M\qquad\text{a.e. in }\Omega\times(0,T),
\]
where the constant $M=M\big(T,q\big)$ is \emph{independent of $\Lambda$ and
$\nu$}.
\end{lemma}

\begin{proof}
Let $N_k=\Lambda+M(1-2^{-k-1}),k\in N$, $M$ is a large positive number to be chosen precisely later.
In addition, $x_{+}=\max{\{x,0\}}.$  First, multiplying $\eqref{eq:gamma1}$ by the test function $(\Gamma_1-N_k)_{+}$, using the fact $(\Gamma_1-N_k)_{+}|_{\partial\Omega}=0$ and $\frac{1}{r^2}\leq1$, we achieve
\ben\label{yita-2}
&&\frac{1}{2}\frac{{\rm d}}{{\rm d}t}\|(\Gamma_1-N_k)_{+}\|_{L^2}^2
+\nu\int_\Omega|\tilde{\nabla}(\Gamma_1-N_k)_{+}|^2{\rm d}\bm{x}\notag\\
&=&\int_\Omega\frac{\partial_z(u_\theta^\nu)^2}{r^2}(\Gamma_1-N_k)_{+}{\rm d}\bm{x}\notag\\
&\leq&\int_\Omega|u_\theta^\nu|^2\partial_z(\Gamma_1-N_k)_{+}{\rm d}\bm{x}\notag\\
&\leq&\frac{\nu}{2}\int_\Omega|\tilde{\nabla}(\Gamma_1-N_k)_{+}|^2{\rm d}\bm{x}+ C\nu^{-1}\int_\Omega|u_\theta^\nu|^4\cdot1_{\{\Gamma_1\geq N_k\}}{\rm d}\bm{x},
\een
where $1_{\{\Gamma_1 \geq N_k\}}$ denotes the characteristic function of the set $\{ (\bm{x}, t) \in \Omega \times [0, T] : \Gamma_1(\bm{x}, t) \geq N_k \}$.
Denoting
\ben\label{yita-30}
A_k=\|(\Gamma_1-N_k)_{+}(t)\|_{L_t^\infty L^2}^2+\nu\|\tilde{\nabla}(\Gamma_1-N_k)_{+}\|_{L_t^2L^2}^2,
\een
it is clear that
\ben\label{yita-4}
A_k
&\leq& C\nu^{-1}\int_0^T\int_\Omega|u_\theta^\nu|^4\cdot1_{\{\Gamma_1\geq N_k\}}{\rm d}\bm{x}{\rm d}t\notag\\
&\leq&C\nu^{-1}\|u_\theta^\nu\|_{L_t^\infty L^q}^4\int_0^T\Big|\{\Gamma_1\geq N_k\}\Big|^{1-\frac4q}{\rm d}t.
\een

If $\Gamma_1\geq N_k$, it shows
\beno
(\Gamma_1-N_{k-1})_{+}=(\Gamma_1-N_{k})_{+}+N_k-N_{k-1}\geq2^{-k-1}M.
\eeno
Hence,
\ben\label{yita-40}
\left|\{\Gamma_1\geq N_k\}\right|
\leq\int_{\{\Gamma_1\geq N_k\}}\Big[\frac{2^{k+1}}{M}(\Gamma_1-N_{k-1})_{+}\Big]^4{\rm d}\bm{x}
\leq\Big(\frac{2^{k+1}}{M}\Big)^4\|(\Gamma_1-N_{k-1})_{+}\|_{L^4}^4.
\een
Moreover, according to the assumption $\|ru_{0\theta}^\nu\|_{L^{q}}=O(\nu^{\frac12-\frac1q})$ and Proposition \ref{prop:swirl}, it shows for $r\geq1,$
\ben\label{xuanliu}
\|u_\theta^\nu\|_{L^\infty_tL^q}^4\leq\|ru_\theta^\nu\|_{L^\infty_tL^q}^4
\leq\|ru_{0\theta}^\nu\|_{L^q}^4\leq C\nu^{2-\frac4q}.
\een
Putting \eqref{yita-40} into \eqref{yita-4}, in line with \eqref{xuanliu} and $\nu\leq1$, it yields
\ben\label{yita-41}
A_k
&\leq& C\nu^{-1}\|u_\theta^\nu\|_{L_t^\infty L^q}^4\Big(\frac{2^{k+1}}{M}\Big)^{4(1-\frac4q)}\int_0^T\|(\Gamma_1-N_{k-1})_{+}\|_{L^4}^{4(1-\frac4q)}{\rm d}t\notag\\
&=&C\nu^{-1}\|u_\theta^\nu\|_{L_t^\infty L^q}^4\Big(\frac{2^{k+1}}{M}\Big)^{4(1-\frac4q)}\notag\\
&&\times\left(\int_0^T\|(\Gamma_1-N_{k-1})_{+}\|_{L^2}^{2(1-\frac4q)}\|\tilde{\nabla}(\Gamma_1-N_{k-1})_{+}\|_{L^2}^{2(1-\frac4q)}{\rm d}t+\int_0^T\|(\Gamma_1-N_{k-1})_{+}\|_{L^2}^{4(1-\frac4q)}{\rm d}t\right)
\notag\\
&\leq&C\nu^{-1}\|u_\theta^\nu\|_{L_t^\infty L^q}^4\Big(\frac{2^{k+1}}{M}\Big)^{4(1-\frac4q)}\Big(\nu^{-(1-\frac4q)}A_{k-1}^{2(1-\frac4q)}T^{\frac4q}+T A_{k-1}^{2(1-\frac4q)}\Big)\notag\\
&\leq& C_1(T,q)\nu^{-(2-\frac4q)}\|u_\theta^\nu\|_{L_t^\infty L^q}^4\Big(\frac{2^{k+1}}{M}\Big)^{4(1-\frac4q)}A_{k-1}^{2(1-\frac4q)}\notag\\
&\leq&C_1(T,q)\Big(\frac{2^{k+1}}{M}\Big)^{4(1-\frac4q)}A_{k-1}^{2(1-\frac4q)}.
\een
Besides,
\beno
\Big|\Big\{\Gamma_1\geq N_0\Big\}\Big|\leq\Big(\frac{2}{M}\Big)^4\|(\Gamma_1-\Lambda)_{+}\|_{L^4}^4,
\eeno
by means of \eqref{yita-4}, one can attain
\ben\label{yita-5}
A_0&\leq& C\nu^{-1}\|u_\theta^\nu\|_{L_t^\infty L^q}^4
\Big(\frac{2}{M}\Big)^{4(1-\frac4q)}\int_0^T\|(\Gamma_1-\Lambda)_{+}\|_{L^4}^{4(1-\frac4q)}{\rm d}t.
\een
Multiplying $(\Gamma_1-\Lambda)_{+}$ with the equation $\eqref{eq:gamma1}$, together with the fact $(\Gamma_1-\Lambda)_{+}|_{\partial\Omega}=0$, there holds
\ben\label{diyiji}
&&\frac{1}{2}\frac{{\rm d}}{{\rm d}t}\|(\Gamma_1-\Lambda)_{+}\|_{L^2}^2
+\nu\int_\Omega|\tilde{\nabla}(\Gamma_1-\Lambda)_{+}|^2{\rm d}\bm{x}\notag\\
&=&\int_\Omega\frac{\partial_z(u_\theta^\nu)^2}{r^2}(\Gamma_1-\Lambda)_{+}{\rm d}\bm{x}\notag\\
&\leq&\frac\nu2\int_\Omega|\tilde{\nabla}(\Gamma_1-\Lambda)_{+}|^2{\rm d}\bm{x}
+C\nu^{-1}\|u_\theta^\nu\|_{L^4}^4.
\een
Moreover, by the standard interpolation inequality, \eqref{xuanliu} and Proposition \ref{prop:swirl}, we have
\ben\label{diyiji2}
\|u_\theta^\nu\|_{L^4}^4
\le
C\|u_\theta^\nu\|_{L^2}^{\frac{2(q-4)}{q-2}}
\|u_\theta^\nu\|_{L^q}^{\frac{2q}{q-2}}
\le C\nu.
\een
Inserting \eqref{diyiji2} into \eqref{diyiji}, we are able to get
\beno
\|(\Gamma_1-\Lambda)_{+}\|_{L_t^\infty L^2}^2+\nu\int_0^T\|\tilde{\nabla}(\Gamma_1-\Lambda)_{+}\|_{L^2}^2{\rm d}t
\leq CT,
\eeno
where \(C\) is independent of \(\nu\).
Thus, using \eqref{xuanliu}, we update \eqref{yita-5} as
\ben\label{yita-7}
A_0&\leq& C\nu^{-1}\|u_\theta^\nu\|_{L_t^\infty L^q}^4
\Big(\frac{2}{M}\Big)^{4(1-\frac4q)}\notag\\
&&\times\left(\int_0^T\|(\Gamma_1-\Lambda)_{+}\|_{L^2}^{2(1-\frac4q)}\|\tilde{\nabla}(\Gamma_1-\Lambda)_{+}\|_{L^2}^{2(1-\frac4q)}{\rm d}t+\int_0^T\|(\Gamma_1-\Lambda)_{+}\|_{L^2}^{4(1-\frac4q)}{\rm d}t\right)
\notag\\
&\leq&C\nu^{-1}\|u_\theta^\nu\|_{L_t^\infty L^q}^4\Big(\frac{2}{M}\Big)^{4(1-\frac4q)}\Big(\nu^{-(1-\frac4q)}T^{\frac4q}+T \Big)\notag\\
&\leq&C_2(T,q)\nu^{-(2-\frac4q)}\|u_\theta^\nu\|_{L_t^\infty L^q}^4\Big(\frac{2}{M}\Big)^{4(1-\frac4q)}\notag\\
&\leq&C_2(T,q)M^{-4(1-\frac4q)}.
\een

To apply \eqref{yasuo1} and \eqref{yasuo2}, we take
$M=M(T,q)$
such that
\beno
M^{8+\frac{128}{q(q-8)}}\geq C_2(t,q)C_1(t,q)^{\frac{q}{q-8}}2^{\frac{4(3q^2-28q+64)}{(q-8)^2}}.
\eeno
Therefore, Lemma \ref{giorgi} ensures that
$$\lim_{k\rightarrow\infty}A_k=0.$$
In this way, it has
$\Gamma_1(\bm{x},t)\leq \Lambda+M.$
\vskip .1in
Applying the same argument to $-\Gamma_1$, we also deduce
$\Gamma_1(\bm{x},t)\geq-(\Lambda+M).$
Thus, we end up with
\ben\label{yita-21}
|\Gamma_1|\leq \Lambda+M.
\een
This completes the proof.
\end{proof}
\begin{remark}
\label{rem:q-threshold}
The condition $q>8$ arises from the fact that the truncated energy levels satisfy a
recurrence of the form
\[
 A_k\le C_{T,q}\left(\frac{2^{k+1}}{M}\right)^{4(1-\frac4q)}
          A_{k-1}^{\,2-\frac8q}.
\]
The standard De Giorgi iteration requires the exponent of $A_{k-1}$
to be strictly greater than one, that is, $2-\frac8q>1$, or equivalently
$q>8$. At $q=\infty$, the recurrence is quadratic. This restriction is therefore a sufficient condition imposed by
this method; it is not claimed to be an optimal threshold
for the vanishing viscosity limit.
\end{remark}
\subsection{The wall trace}

\begin{lemma}\label{lem:trace}
Let $p>2$, $R\ge1$, $\theta=\frac{p-2}{2p-2}$, and put
$X_R:=\esssup_{t}\ul{\Gamma(t)}_R$. Then for sufficient small $\varepsilon>0$,
\ben\label{Gamma-FR}
\Lambda\le \varepsilon\,X_R +C_\varepsilon\,\|\bm{u}^\nu\|_{L_t^\infty L^2(\Omega)},
\een
where $C_\varepsilon$ is independent of $\nu$.
\end{lemma}

\begin{proof}
From Theorem \ref{glwp}, we know that the field $\uu^\nu(t)$ satisfies
the assumptions of Proposition~\ref{prop:ulW1p}, and $Z(R)<\infty$. By
Lemma~\ref{lem:GN}, $\tu^\nu(t)$ is continuous up to the wall on each $D_{R/2}(z_0)$, and by
\eqref{eq:GN-inf} and \eqref{eq:ulW1p},
\beno
|u_z^\nu(1,z_0,t)|&\le&\|\tu^\nu(t)\|_{\widetilde{L^\infty}(D_{R/2}(z_0))}\\
&\le& C\,\|\tu^\nu(t)\|_{\widetilde{L^2}(D_{R/2}(z_0))}^{\theta}\,[Z(R/2)]^{1-\theta}\\
&\le& C\,\|\bm{u}^\nu\|_{ L^2(\Omega)}^{\theta}\big(\|\bm{u}^\nu\|_{ L^2(\Omega)}+\ul{\Gamma(t)}_R\big)^{1-\theta}\\
&\le&\varepsilon\ul{\Gamma(t)}_R+C_\varepsilon\|\bm{u}^\nu\|_{ L^2(\Omega)}.
\eeno
Taking $\sup\limits_{z_0}$ in the left side, we get the desired estimates \eqref{Gamma-FR}.
\end{proof}
\begin{proof}[\textbf{Proof of Proposition~\ref{prop:master}}]
We work with $R=1$, so $X=X_1$; we write $c_1=|\Dc_1(z_0)|$ bacause of Lemma~\ref{lem:ul}(i).

By Lemma~\ref{lem:g1} and
Lemma~\ref{lem:ul}(iii), one has for a.e. $t$,
$
\ul{\Gamma_1(t)}_1\le(\Lambda+M)\,c_1^{1/p} .
$
By Lemma~\ref{lem:g2},
Lemma~\ref{lem:ul}(iii),
$\ul{\Gamma_2(t)}_1\le\|\Gamma_0\|_{L^p}$.
Combining the above estimates and invoking Lemma ~\ref{lem:trace} with
$R=1$,
\ben\label{eq:X-first}
X\le \|\Gamma_0\|_{L^p}+M\,c_1^{1/p}+c_1^{1/p}\,\Lambda, \qquad\Lambda\le C_\varepsilon \|\bm{u}^\nu\|_{L_t^\infty L^2(\Omega)}+\varepsilon X
.
\een
Substituting the second inequality into the first,
and choosing $\varepsilon$ with $c_1^{1/p}\varepsilon\le\tfrac12$, we get
$$X\le 2\|\Gamma_0\|_{L^p}+2M\,c_1^{1/p}+C_\varepsilon \|\bm{u}^\nu\|_{L_t^\infty L^2(\Omega)}.$$
With the energy bound $\|\bm{u}^\nu\|_{L^\infty_tL^2}\le C$ and
$M\le C$ (both $\nu$--uniform), we obtain $X\le C$.
 This proves the proposition.
\end{proof}

\begin{corollary}\label{cor:uniform}
Under the assumptions of Proposition~\ref{prop:master}, for every $R\ge1$ there is $C_R$,
independent of $\nu\in(0,1]$, such that
\begin{enumerate}[label=\rm(\roman*)]
\item $\|\Gamma_1\|_{L^\infty(\Omega\times(0,T))}\le C_1+M$;
\item $\esssup_t\ul{\Gamma(t)}_R\le C_R$; in particular
$\|\Gamma\|_{L^\infty((0,T);L^p(\Omega\cap B_R))}\le C_R$ and
$\|\omega_\theta\|_{L^\infty((0,T);L^p(\Omega\cap B_R))}\le RC_R$;
\item $\sup\limits_{t}\|\tu^\nu(t)\|_{W^{1,p}(\Omega\cap B_R)}\le C_R$ (three-dimensional norm).
\end{enumerate}
\end{corollary}

\begin{proof}
Assertion (i) follows immediately from Lemma~\ref{lem:g1} and Proposition~\ref{prop:master}.

For (ii), using the decomposition $\Gamma=\Gamma_1+\Gamma_2$, Lemma~\ref{lem:ul}(iii), Lemma~\ref{lem:g2}, and part (i), we obtain, for a.e. $t\in(0,T)$,
\[
\begin{aligned}
 [[\Gamma(t)]]_R
 &\le [[\Gamma_1(t)]]_R+[[\Gamma_2(t)]]_R  \\
 &\le c_R^{1/p}\|\Gamma_1\|_{L^\infty(\Omega\times(0,T))}
      +\|\Gamma_2(t)\|_{L^p(\Omega)} \\
 &\le c_R^{1/p}(C_1+M)+\|\Gamma_0\|_{L^p(\Omega)}
 \le C_R .
\end{aligned}
\]
Hence, by Lemma~\ref{lem:ul}(iv),
\[
 \|\Gamma\|_{L^\infty((0,T);L^p(\Omega\cap B_R))}
 \le C_R.
\]
Since $\omega_\theta^\nu=r\Gamma$ and $r\le R$ on $\Omega\cap B_R$, it follows that
\[
 \|\omega_\theta^\nu\|_{L^\infty((0,T);L^p(\Omega\cap B_R))}
 \le C_R.
\]

Finally, applying Proposition~\ref{prop:ulW1p} with radius $2R$ and using part (ii), we obtain
\[
 \sup_{0<t<T}\sup_{z_0\in\mathbb R}
 \|\widetilde{\bm u}^\nu(t)\|_{W^{1,p}(D_R(z_0))}
 \le
 C_R\left(
 \|\bm u^\nu\|_{L^\infty((0,T);L^2(\Omega))}
 +\operatorname*{ess\,sup}_{0<t<T}[[\Gamma(t)]]_{2R}
 \right)
 \le C_R .
\]
Since the meridian section of $\Omega\cap B_R$ is contained in $D_R(0)$, the equivalence of the flat and three-dimensional norms on this fixed region yields
\[
 \sup_{0<t<T}
 \|\widetilde{\bm u}^\nu(t)\|_{W^{1,p}(\Omega\cap B_R)}
 \le C_R,
\]
which proves (iii).
\end{proof}

\section{The vanishing viscosity limit}
\label{sec:inviscid}

\subsection{Time compactness}
\label{subsec:time}

\begin{lemma}
\label{lem:time-compactness}
Under the assumptions of Theorem~\ref{thm:main}, let
$\nu_j\to0$.
Then, for every $T>0$ and $R>1$, the sequence
$\{\bm u^{\nu_j}\}$ is relatively compact in
$
C([0,T];L^2(\Om\cap B_R)).
$
\end{lemma}

\begin{proof}
For any $T>0, R>1$, denote $U_R:=\Omega\cap B_R$. In order to obtain the desired results, we need to verify the two conditions of the
Arzel\`a--Ascoli theorem.

\emph{(i) Relative compactness at each time.}
Corollary \ref{cor:uniform} and Proposition \ref{prop:swirl} imply, for some $p>2$,
\[
 \sup_j\sup_{0\le t\le T}\|\tu^{\nu_j}(t)\|_{W^{1,p}(U_R)}\le C_{R,T},
 \qquad
 \sup_{0\le t\le T}\|u_\theta^{\nu_j}(t)\|_{L^2(U_R)}
 \le C_{R,T}\sqrt{\nu_j}\longrightarrow0.
\]
Since $W^{1,p}(U_R)\hookrightarrow\hookrightarrow L^2(U_R)$, it follows that
$\{\bm u^{\nu_j}(t_j)\}$ is relatively compact in $L^2(U_R)$
for every choice of $t_j\in[0,T]$.

\emph{(ii) Equicontinuity in time.}
Let $\varphi\in C_0^\infty(\overline\Om)$
be divergence-free and tangent to
$\partial\Om$.
By the Navier--Stokes weak formulation,
\[
\begin{aligned}
\left(\bm u^{\nu_j}(t)-\bm u^{\nu_j}(s),\varphi\right)_{L^2(\Om)}
={}&\int_s^t\!\int_\Om
(\bm u^{\nu_j}\otimes \bm u^{\nu_j}):\nabla\varphi
\,\mathrm{d}\bm x\,\mathrm{d}\tau-2\nu_j\int_s^t\!\int_\Om
D(\bm u^{\nu_j}):D(\varphi)
\,\mathrm{d}\bm x\,\mathrm{d}\tau\\
&-\alpha\nu_j\int_s^t\!\int_{\partial\Om}
\bm u_{\tau}^{\nu_j}\cdot\varphi_\tau
\,\mathrm{d}\bm S\,\mathrm{d}\tau.
\end{aligned}
\]
The uniform $L^2$ estimate
controls the convective term by
\begin{equation}\label{eq:convective-increment}
 \left|\int_s^t\!\int_\Om
  (\bm u^{\nu_j}\otimes\bm u^{\nu_j}):\nabla\varphi\,{\rm d}\bm{x}\,{\rm d}\tau\right|
 \le C\|\nabla\varphi\|_{L^\infty(\Om)}|t-s|.
\end{equation}
The energy and boundary dissipation estimates, together with
Cauchy--Schwarz, give
\begin{align}
 \left|2\nu_j\int_s^t\!\int_\Om
 D(\bm u^{\nu_j}):D(\varphi)\,{\rm d}\bm{x}\,{\rm d}\tau\right|
 &\le C\sqrt{\nu_j}\,\|D(\varphi)\|_{L^2(\Om)}|t-s|^{1/2},
 \label{eq:viscous-increment}\\
 \left|\alpha\nu_j\int_s^t\!\int_{\partial\Om}
 \bm u^{\nu_j}_\tau\cdot\varphi_\tau\,{\rm d}\bm{S}\,{\rm d}\tau\right|
 &\le C\sqrt{\alpha\nu_j}\,
 \|\varphi_\tau\|_{L^2(\partial\Om)}|t-s|^{1/2}.
 \label{eq:friction-increment}
\end{align}
Since $\nu_j\le1$ and $\alpha\geq0$, we conclude that
\begin{equation}
\label{eq:uniform-weak-equicont}
\left|
(\bm u^{\nu_j}(t)-\bm u^{\nu_j}(s),\varphi)_{L^2(\Om)}
\right|
\le C_{\varphi,T}
\bigl(|t-s|+|t-s|^{1/2}\bigr),
\end{equation}
where $C_{\varphi,T}$ is independent of $j$.

We claim that $\{\bm u^{\nu_j}\}$ is equicontinuous
in $L^2(U_R)$.
Otherwise, there exist $\varepsilon_0>0$ and times $s_k,t_k\in[0,T]$
such that
\[
|t_k-s_k|\to0,
\qquad
\|\bm u^{\nu_{jk}}(t_k)-\bm u^{\nu_{jk}}(s_k)\|_{L^2(U_R)}
\ge\varepsilon_0.
\]
Since each $u_j$ is continuous in time,
we may assume, after extraction, that
$j_k\to\infty$.

The uniform global $L^2$ bound allows us
to extract weak limits
\[
\bm u^{\nu_{jk}}(t_k)\rightharpoonup a,
\qquad
\bm u^{\nu_{jk}}(s_k)\rightharpoonup b
\quad\text{in }L^2_\sigma(\Om).
\]
By \eqref{eq:uniform-weak-equicont},
$(a-b,\varphi)_{L^2(\Om)}=0$ for every smooth, compactly supported,
divergence-free test field tangent to $\partial\Om$.
Such test fields are dense in $L^2_\sigma(\Om)$; hence $a=b$.

On the other hand, the spatial compactness
established in (i) yields, up to a further
subsequence,
\[
\bm u^{\nu_{jk}}(t_k)\to a,
\qquad
\bm u^{\nu_{jk}}(s_k)\to b
\quad\text{strongly in }L^2(U_R).
\]
This contradicts the preceding lower bound.
Hence $\{\bm u^{\nu_{j}}\}$ is equicontinuous in
$L^2(U_R)$.
The Arzel\`a--Ascoli theorem proves the assertion.
\end{proof}

\subsection{Proof of Theorem~\ref{thm:main}}
\label{subsec:limit-proof}

\begin{proof}
Fix $T>0$. Lemma~\ref{lem:time-compactness} and a diagonal extraction
yield, along a subsequence,
\[
 \bm{u}^{\nu_j}\longrightarrow \bm u
 \quad\text{in } C([0,T];L^2_{\mathrm{loc}}(\Om)).
\]

We now improve the convergence to
$C([0,T];L^\infty_{\mathrm{loc}}(\Omega))$.
Set
$
w_{j,k}
=\tu^{\nu_j}-\tu^{\nu_k}.
$
Applying Lemma~\ref{lem:GN} yields
\begin{align}\label{CLinfty1}
\|w_{j,k}(t)\|_{\widetilde L^\infty(D_R(0))}
&\le\left(
\|w_{j,k}(t)\|_{\widetilde W^{1,p}(D_R(0))}
\right)^{1-\theta}\left(
\|w_{j,k}(t)\|_{\widetilde L^2(D_R(0))}
\right)^\theta\notag\\
&\le C_{R,T}
\left(
\|w_{j,k}(t)\|_{\widetilde L^2(D_R(0))}
\right)^\theta,
\end{align}
where
$\theta=(p-2)/(2(p-1))>0$.
Since $\Dc_R(0)\subset U_{R+1}=\Omega\cap B_{R+1}$,
the convergence in
$C([0,T];L^2_{\mathrm{loc}}(U_{R+1}))$
implies
\ben\label{CLinfty2}
\sup_{t\in[0,T]}
\|w_{j,k}(t)\|_{\widetilde L^2(D_R(0))}
\longrightarrow0,\quad
\text{as}~j,k\to\infty.
\een
Putting \eqref{CLinfty2} into \eqref{CLinfty1} gives
$$\sup_{t\in[0,T]}
\|w_{j,k}(t)\|_{\widetilde L^\infty(D_R(0))}\longrightarrow0,\quad
\text{as}~j,k\to\infty. $$
The continuity in time follows from Theorem \ref{glwp} and the same argument as above.
Consequently, the sequence
$\{\tu^{\nu_j}\}$ is Cauchy in
$C([0,T];L^\infty(D_R(0)))$.
Because of $L^\infty(D_R(0))\hookrightarrow L^2(D_R(0))$
and the uniqueness of limits
in the latter space, we get
\ben\label{medo}
\tu^{\nu_j}\longrightarrow \bm u
\quad\text{in }
C([0,T];L^\infty(D_R(0))).
\een
Together with $L^\infty(D_R(0))\hookrightarrow L^q(D_R(0))$, it shows
\beno
\|\tu^{\nu_j}-\bm u\|_
{C([0,T];L^q(D_R(0)))}\leq|D_R(0)|^{\frac1q}\|\tu^{\nu_j}-\bm u\|_
{C([0,T];L^\infty(D_R(0)))}\longrightarrow0.
\eeno
On the other hand, since $r\geq1$, the $L^q$ estimate
for the swirl variable yields
\[
    \|u_\theta^\nu\|_{C([0,T];L^q(\Omega))}
    \leq \|ru_{0\theta}^\nu\|_{L^q(\Omega)}
    \leq C\nu^{\frac12-\frac1q}
    \longrightarrow0.
\]
Here the continuity in time follows from Theorem~\ref{glwp}. Consequently,
\[
    \bm u^{\nu_j}\longrightarrow\bm u
    \quad\text{strongly in }
    C([0,T];L^q_{\mathrm{loc}}(\Omega)),
    \qquad 8<q\leq\infty,
\]

It remains to identify the limiting equations. Let
$\phi\in C_0^\infty([0,T)\times\overline\Om)$ satisfy
$\nabla\cdot\phi=0$ and $\phi\cdot \bm n=0$ on $\partial\Om$.
For each $\nu$, the weak formulation reads
\begin{align}
0
&=-\int_0^T\!\!\int_\Omega \bm{u}^\nu\cdot\partial_t\phi\,{\rm d}\bm{x}\,{\rm d}t
 -\int_\Omega \bm{u}_0^\nu\cdot\phi(0)\,{\rm d}\bm{x}
 -\int_0^T\!\!\int_\Omega
 (\bm{u}^\nu\otimes \bm{u}^\nu):\nabla\phi\,{\rm d}\bm{x}\,{\rm d}t
\nonumber\\
&\quad
 +2\nu\int_0^T\!\!\int_\Omega
 D(\bm{u}^\nu):D(\phi)\,{\rm d}\bm{x}\,{\rm d}t
 +\alpha\nu\int_0^T\!\!\int_{\partial\Omega}
\bm u_\tau^\nu\cdot\phi_\tau\,{\rm d}\bm{S}\,{\rm d}t.
\label{eq:ns-weak6}
\end{align}
The compactness argument in Lemma~\ref{lem:time-compactness} also
applies on bounded wall-adjacent regions. Consequently, for every
$R>1$,
\[
 \bm{u}^{\nu_j}\otimes \bm{u}^{\nu_j}
 \longrightarrow \bm{u}\otimes\bm{u}
 \quad\text{strongly in }
 L^1((0,T)\times(\Om\cap B_R)),
\]
which is sufficient for test functions whose support meets the wall.

In addition,
\begin{equation}\label{eq:viscous-vanish}
 \left|2\nu_j\int_0^T\!\int_\Om
 D(\bm{u}^{\nu_j}):D(\phi)\,{\rm d}\bm{x}\,{\rm d}t\right|
 \le C_\phi\sqrt{\nu_j}\longrightarrow0,
\end{equation}
and, since $\alpha$ is fixed,
\begin{equation}\label{eq:friction-vanish}
 \left|\alpha\nu_j\int_0^T\!\int_{\partial\Om}
 \bm u_\tau^{\nu_j}\cdot\phi_\tau\,{\rm d}\bm{S}\,{\rm d}t\right|
 \le C_{\phi,\alpha}\sqrt{\nu_j}\longrightarrow0.
\end{equation}
Passing to the limit in \eqref{eq:ns-weak6}, we obtain
\begin{equation}\label{eq:euler-weak6}
 -\int_0^T\!\int_\Om \bm{u}\cdot\partial_t\phi\,{\rm d}\bm{x}\,{\rm d}t
 -\int_\Om \bm{u}_0\cdot\phi(0)\,{\rm d}\bm{x}
 -\int_0^T\!\int_\Om
   (\bm{u}\otimes \bm{u}):\nabla\phi\,{\rm d}\bm{x}\,{\rm d}t=0.
\end{equation}
Thus $\bm{u}$ satisfies the incompressible Euler equations in the weak
sense, together with the impermeability condition
$\bm{u}\cdot \bm{n}=0$ in the normal-trace sense. The argument holds on every
finite interval $[0,T]$; a diagonal extraction over integer time
horizons provides one subsequence valid for all $T>0$.
This concludes the proof.
\end{proof}

\subsection*{Concluding remark}

In this paper, we have investigated the vanishing viscosity limit of the three-dimensional incompressible Navier-Stokes equations in the exterior of a cylinder, with axisymmetric swirl data and Navier-slip boundary conditions of friction coefficient $\alpha\geq0$.
To overcome the difficulties arising from the boundary condition,
we combine a De Giorgi iteration with wall-uniform local
estimates and a Giaquinta-type iteration to establish
viscosity-uniform local $W^{1,p}$ estimates for the
meridional velocity $\widetilde{\bm u}^\nu$, with $p>2$.
Meanwhile, the prescribed smallness condition
$
\|ru_{0\theta}^\nu\|_{L^q(\Omega)}
    =O\!\left(\nu^{\frac12-\frac1q}\right)
    $
ensures that
$
\|u_\theta^\nu\|_{L^\infty(0,T;L^q(\Omega))}
\longrightarrow0.
$
Together with the global $H^2$-regularity, these estimates yield the strong convergence
\[
\bm u^{\nu_j}\longrightarrow\bm u
\quad\text{in }
C([0,T];L^q_{\mathrm{loc}}(\Omega)),\quad8<q\leq\infty,
\]
for every $T>0$.

To the best of our knowledge, extending the present
global-in-time inviscid-limit result to general
three-dimensional flows remains a challenging problem. We therefore focus on whether similar boundary layer phenomenon holds for other classes of flows with special symmetries. In this direction, it would
be interesting to examine the
corresponding vanishing viscosity limit for incompressible helical flow in an infinitely large cylinder under
Navier--slip boundary conditions.
Unlike the source-free axisymmetric swirl equation,
the helical swirl equation contains a
viscosity-dependent vorticity source term,
whose control is further complicated by
the presence of boundary couplings.
This problem is currently under investigation
by the authors and will be presented in the near future.

\section*{Acknowledgement}
Jitao Liu was partially supported by National Natural Science Foundation of China under grant No.
12471218. The authors used ChatGPT  to assist with
language refinement, literature exploration. The authors assume responsibility
for all content.

\appendix
\section{Proofs for Section~\ref{sec:prel}}
\label{app:proofs-prel}

\subsection{Proof of Lemma~\ref{lem:ul}}
\begin{proof}
(i) holds because \(z\mapsto z+c\) preserves \(\Omega\), the wall and the measure. (ii) and (iii)
follow from \(\Dc_s(z_0)\subset\Dc_t(z_0)\subset\Omega\). For (iv), if \(r>1\) and
\(r^2+z^2<R^2\) then \((r-1)^2+z^2<r^2+z^2<R^2\).
\end{proof}
\subsection{Proof of Lemma~\ref{lem:divcurl}}
\begin{proof}
Set $\sigma=r-1$ and extend $v=(v_r,v_z)$ from $\{\sigma>0\}$
to $V=(V_r,V_z)$ on $\mathbb R^2$ by
\[
 V_r(\sigma,z)=\operatorname{sgn}(\sigma)
    v_r(1+|\sigma|,z),\qquad
 V_z(\sigma,z)=v_z(1+|\sigma|,z).
\]
Since $v_r|_{r=1}=0$, it follows that
$V\in W^{1,p}(\mathbb R^2)$ and $\supp V$ is compact.
By direct calculations, we know $\widetilde{\operatorname{div}} V$ is the even extension of $\widetilde{\operatorname{div}}v$,
whereas $\widetilde{\operatorname{curl}}V$ is the odd extension of
$\widetilde{\operatorname{curl}}v$.
The div--curl estimate in the whole space, which follows from the
$L^p$-boundedness of the Riesz transforms, gives
\[
 \|\nabla V\|_{L^p(\mathbb R^2)}
 \le C_p\bigl(
 \|\operatorname{div}V\|_{L^p(\mathbb R^2)}
 +\|\operatorname{curl}V\|_{L^p(\mathbb R^2)}\bigr).
\]
Each norm on $\mathbb R^2$ is $2^{1/p}$ times the corresponding
norm on $\Pi$, and the desired inequality follows.
\end{proof}

\subsection{Proof of Proposition~\ref{prop:ulW1p}}
\begin{proof}
Fix \(z_0\in\mathbb R\) and
\[
\frac R2\le s<t\le R.
\]
Choose a cut-off function
\[
\zeta=\zeta_{s,t,z_0}\in C^\infty(\overline\Pi)
\]
such that
\ben\label{zeta}
0\le\zeta\le1,\qquad
\zeta\equiv1~\text{on }D_s(z_0),\qquad
\operatorname{supp}\zeta\subset\overline{D_t(z_0)},
\een
and
\[
|\nabla\zeta|\le\frac{C}{t-s}.
\]
The field \(\bm v:=\zeta\tu\) belongs to
\(W^{1,p}(\Pi)\) (as \(Z(R)<\infty\)), has bounded support, and \(v_r=\zeta u_r=0\) on \(\{r=1\}\).
By \eqref{eq:divcurl-id},
\[
\tdiv\,\bm v=-\zeta\frac{u_r}{r}+\tu\cdot\tn\zeta,\qquad
\tcurl\,\bm v=\zeta\,r\Gamma+u_r\partial_z\zeta-u_z\partial_r\zeta .
\]
Recalling \eqref{zeta}, we know on $D_s(z_0),$
\beno
\bm v=\tu,\quad\tn\bm v=\tn(\zeta\tu)=\zeta\tn\tu+\tu\otimes\tn\zeta=\tn\tu,
\eeno
which implies that
\beno
\|\tu\|_{L^p(D_s(z_0))}=\|\bm v\|_{L^p(D_s(z_0))},\quad\|\tn\tu\|_{L^p(D_s(z_0))}=\|\tn\bm v\|_{L^p(D_s(z_0))}.
\eeno
Since \(1\le r\le1+R\) on \(D_t(z_0)\) and \(t-s\le R/2\),
Lemma~\ref{lem:divcurl}, \eqref{eq:flat-vs-3d}, \eqref{eq:GN-p} gives that
\begin{align}
\|\tu\|_{W^{1,p}(D_s)}
&\le\|\bm v\|_{L^p(D_s)}+\|\tn\bm v\|_{L^p(D_s)}\notag\\
&\le \|\bm v\|_{L^p(D_t)}+\|\tn\bm v\|_{L^p(D_t)}\notag\\
&\le \Big(1+2C_p+\frac{4C_p}{t-s}\Big)\|\tu\|_{L^p(D_t)}+C_p(1+R)\|\Gamma\|_{L^p(D_t)}\notag\\
&\le \Big[(1+2C_p)\frac{R}{2(t-s)}+\frac{4C_p}{t-s}\Big]\|\tu\|_{L^p(D_t)}+C_p(1+R)\|\Gamma\|_{L^p(\Dc_t(z_0))}\notag\\
&\le \frac{K_1}{t-s}\|\tu\|_{L^p(D_t)}+C_p(1+R)\ul{\Gamma}_R\notag\\
&\le \frac{K_1C}{t-s}\,\|\bm{u}\|_{L^2(\Omega)}^{1-\theta}\,\|\tu\|_{W^{1,p}(D_t)}^{\theta}+C_p(1+R)\ul{\Gamma}_R\notag\\
&\le \frac12\|\tu\|_{W^{1,p}(D_t)}+\frac{K_2}{(t-s)^{\beta}}\|\bm{u}\|_{L^2(\Omega)}+C_p(1+R)\ul{\Gamma}_R,
\label{eq:ga}
\end{align}
where \(K_1=K_1(p,R), K_2=K_2(p,R)\) and \(\beta:=\frac{1}{1-\theta}=\frac{2(p-1)}{p}\).

Since
\(\|\tu\|_{W^{1,p}(D_t(z_0))}\le Z(t)\) and the right-hand side no longer depends on \(z_0\), we may
take \(\sup\limits_{z_0}\) on the left and obtain
\begin{equation}\label{eq:caccioppoli}
Z(s)\le\frac12Z(t)+\frac{K_2\,\|\uu\|_{L^2(\Omega)}}{(t-s)^\beta}+C_p(1+R)\ul{\Gamma}_R,
\qquad R/2\le s<t\le R .
\end{equation}
Since \(Z(R)<\infty\) on \([R/2,R]\),
using Lemma~\ref{lem:giaquinta} with \(\vartheta=\frac12\), \(\rho_0=R/2\), \(\rho_1=R\) yields
\eqref{eq:ulW1p}.
\end{proof}

\subsection{Proof of Lemma~\ref{lem:stokes-navier}}
\begin{proof}
Set
\[
\bm{F}=\bm{f}+\bm{u}.
\]
Since \(\bm{u}\in H^1(\Omega)\), we have \(\bm{F}\in L^2(\Omega)\).
Rewriting \eqref{eq:stationary-stokes-navier} as
\[
\bm{u}-\Delta \bm{u}+\nabla p=\bm{F},
\]
we may apply the \(L^2\) resolvent theory for the Stokes system with
Navier boundary conditions established in
\cite[Theorem~1.2]{FR}, with \(q=2\) and
\(\lambda=1\).

More precisely, there exists a strong solution \((\bm{v},\pi)\) of
\[
\bm{v}-\Delta \bm{v}+\nabla\pi=\bm{F}
\]
subject to the same divergence constraint and Navier-slip boundary
conditions, such that
\[
\bm{v}\in H^2(\Omega)^3,\qquad
\nabla\pi\in L^2(\Omega)^3,
\]
and
\[
\|\bm{v}\|_{H^2(\Omega)}
+\|\nabla\pi\|_{L^2(\Omega)}
\leq C\|\bm{F}\|_{L^2(\Omega)}.
\]

It remains to identify \(\bm{v}\) with the given weak solution \(\bm{u}\).
Let \(\bm{w}=\bm{u}-\bm{v}\). Then \(\bm{w}\) satisfies
\[
\bm{w}-\Delta \bm{w}+\nabla(p-\pi)=0,
\qquad
\nabla\cdot \bm{w}=0,
\]
together with the homogeneous Navier-slip boundary conditions.
Testing the equation by \(\bm{w}\) and using the corresponding
integration-by-parts formula gives
\[
\|\bm{w}\|_{L^2(\Omega)}^2
+2\|D(\bm{w})\|_{L^2(\Omega)}^2
+\alpha\|\bm{w}_\tau\|_{L^2(\partial\Omega)}^2
=0.
\]
Consequently, \(\bm{w}=0\), and hence \(\bm{u}=\bm{v}\). Therefore,
\[
\|\bm{u}\|_{H^2(\Omega)}
+\|\nabla p\|_{L^2(\Omega)}
\leq
C\|\bm{f}+\bm{u}\|_{L^2(\Omega)}
\leq
C\left(
\|\bm{f}\|_{L^2(\Omega)}
+\|\bm{u}\|_{L^2(\Omega)}
\right),
\]
which proves the assertion.
\end{proof}


\begin{thebibliography}{10}
\bibitem{AS} K. Abe and G.~A. Seregin, {\it Axisymmetric flows in the exterior of a cylinder}, Proc. Roy. Soc. Edinburgh Sect. A 150 (2020), no. 4, 1671--1698; MR4122431.
\bibitem{Ayd} M.~S. Ayd{\i}n, {\it Inviscid limit on $L^{p}$-based Sobolev conormal spaces for the 3D Navier-Stokes equations with the Navier-boundary conditions}, Comm. Partial Differential Equations 51 (2026), no. 4, 473--504; MR5112235.

\bibitem{AK} M.~S. Ayd{\i}n and I. Kukavica, {\it Uniform bounds and the inviscid limit for the Navier-Stokes equations with Navier boundary conditions}, SIAM J. Math. Anal. 57 (2025), no. 4, 4165--4190; MR4941925.

\bibitem{CMR98} T. Clopeau, A. Mikeli\'c and R. Robert, {\it On the vanishing viscosity limit for the $2{\rm D}$ incompressible Navier-Stokes equations with the friction type boundary conditions}, Nonlinearity 11 (1998), no. 6, 1625--1636; MR1660366.



\bibitem{CKV15} P. Constantin, I. Kukavica and V.~C. Vicol, {\it On the inviscid limit of the Navier-Stokes equations}, Proc. Amer. Math. Soc. 143 (2015), no. 7, 3075--3090; MR3336632.


\bibitem{FR} R. Farwig and V. Rosteck, {\it Resolvent estimates of the Stokes system with Navier boundary conditions in general unbounded domains}, Adv. Differential Equations 21 (2016), no. 5-6, 401--428; MR3473580.


\bibitem{Galdi} G.~P. Galdi, {\it An introduction to the mathematical theory of the Navier-Stokes equations}, second edition, Springer Monographs in Mathematics, Springer, New York, 2011; MR2808162.
\bibitem{Giaquinta} M. Giaquinta, {\it Multiple integrals in the calculus of variations and nonlinear elliptic systems}, Annals of Mathematics Studies, 105, Princeton Univ. Press, Princeton, NJ, 1983; MR0717034.
\bibitem{Giusti} E. Giusti, {\it Direct methods in the calculus of variations}, World Sci. Publ., River Edge, NJ, 2003; MR1962933.


\bibitem{IP06} D. Iftimie and G. Planas, {\it Inviscid limits for the Navier-Stokes equations with Navier friction boundary conditions}, Nonlinearity 19 (2006), no. 4, 899--918; MR2214949.

\bibitem{IS11} D. Iftimie and F. Sueur, {\it Viscous boundary layers for the Navier-Stokes equations with the Navier slip conditions}, Arch. Ration. Mech. Anal. 199 (2011), no. 1, 145--175; MR2754340.


\bibitem{Kato84} T. Kato, {\it Remarks on zero viscosity limit for nonstationary Navier-Stokes flows with boundary}, in {\it Seminar on nonlinear partial differential equations (Berkeley, Calif., 1983)}, 85--98, Math. Sci. Res. Inst. Publ., 2, Springer, New York, 1984; MR0765230.

\bibitem{Kel06} J.~P. Kelliher, {\it Navier-Stokes equations with Navier boundary conditions for a bounded domain in the plane}, SIAM J. Math. Anal. 38 (2006), no. 1, 210--232; MR2217315.

\bibitem{Ladyzhenskaya}
O.~A. Ladyzhenskaya,
\emph{Unique global solvability of the three-dimensional Cauchy problem for the
Navier--Stokes equations in the presence of axial symmetry},
Zap. Nauchn. Sem. Leningrad. Otdel. Mat. Inst. Steklov. (LOMI) \textbf{7} (1968),
155--177 (in Russian).
\bibitem{LSU} O.~A. Ladyzhenskaya, V.~A. Solonnikov and N.~N. Ural{\cprime}tseva, {\it Linear and quasilinear equations of parabolic type}, translated from the Russian by S. Smith, Translations of Mathematical Monographs, Vol. 23, Amer. Math. Soc., Providence, RI, 1968; MR0241822.


\bibitem{Liu} J. Liu, {\it Vanishing viscosity limit for incompressible axisymmetric flow in the exterior of a cylinder}, Nonlinearity 37 (2024), no. 5, Paper No. 055020, 21 pp.; MR4736015.

\bibitem{LNP} M.~C. Lopes-Filho, H.~J. Nussenzveig~Lopes and G. Planas, {\it On the inviscid limit for two-dimensional incompressible flow with Navier friction condition}, SIAM J. Math. Anal. 36 (2005), no. 4, 1130--1141; MR2139203.

\bibitem{Mae14} Y. Maekawa, {\it On the inviscid limit problem of the vorticity equations for viscous incompressible flows in the half-plane}, Comm. Pure Appl. Math. 67 (2014), no. 7, 1045--1128; MR3207194.


\bibitem{MT} Y. Maekawa and Y. Terasawa, {\it The Navier-Stokes equations with initial data in uniformly local $L^p$ spaces}, Differential Integral Equations 19 (2006), no. 4, 369--400; MR2215625.


\bibitem{SC98} M.~M.~L. Sammartino and R.~E. Caflisch, {\it Zero viscosity limit for analytic solutions of the Navier-Stokes equation on a half-space. II. Construction of the Navier-Stokes solution}, Comm. Math. Phys. 192 (1998), no. 2, 463--491; MR1617538.
\bibitem{BdVC10} H. Beir\~ao~da~Veiga and F. Crispo, {\it Sharp inviscid limit results under Navier type boundary conditions. An $L^p$ theory}, J. Math. Fluid Mech. 12 (2010), no. 3, 397--411; MR2674070.
\bibitem{MR12} N. Masmoudi and F. Rousset, {\it Uniform regularity for the Navier-Stokes equation with Navier boundary condition}, Arch. Ration. Mech. Anal. 203 (2012), no. 2, 529--575; MR2885569.


\bibitem{Ukhovskii-Yudovich}
M.~R. Ukhovskii and V.~I. Yudovich,
\emph{Axially symmetric flows of ideal and viscous fluids filling the whole space},
J. Appl. Math. Mech. \textbf{32} (1968), no.~1, 52--61.
\end{thebibliography}
\end{document}